\documentclass[12pt,letterpaper]{amsart}

\usepackage[T1]{fontenc}
\usepackage{amsmath,amssymb}
\usepackage{graphicx}
\usepackage{tikz-cd}
\usepackage{mathrsfs}
\usepackage[hidelinks]{hyperref}
\usepackage{microtype}

\DeclareMathOperator{\Hom}{Hom}
\DeclareMathOperator{\Pic}{Pic}

\numberwithin{equation}{section}

\makeatletter
\def\@seccntformat#1{\ifcsname #1@numfont\endcsname
\protect\textup{\csname #1@numfont\endcsname
\csname the#1\endcsname
\protect\@secnumpunct}\else
\protect\textup{\protect\@secnumfont
\csname the#1\endcsname
\protect\@secnumpunct}\fi}
\def\subsection@numfont{\protect\bfseries}
\makeatother

\theoremstyle{plain}
\newtheorem{theorem}[subsection]{Theorem}
\newtheorem{proposition}[subsection]{Proposition}
\newtheorem{lemma}[subsection]{Lemma}
\newtheorem{corollary}[subsection]{Corollary}

\theoremstyle{definition}
\newtheorem{definition}[subsection]{Definition}
\newtheorem{remark}[subsection]{Remark}

\title{GEOMETRIC CLASS FIELD THEORY AND ABELIANIZED NORI FUNDAMENTAL GERBES}
\author{KENTO YAMASHIRO}
\address{Graduate School of Mathematics, Nagoya University,
Furo-cho, Chikusa-ku, Nagoya 464-8602, Japan}
\email{yamashiro.kento.x4@s.mail.nagoya-u.ac.jp}
\date{December 7, 2026}

\begin{document}

\begin{abstract}
Let $X$ be a smooth, projective, and geometrically connected
curve over an arbitrary field $k$, let $U$ be a nonempty
open subscheme of $X$, and let $G$ be a commutative group
scheme locally of finite type over $k$.
We establish geometric class field theory for $U$
with coefficients in $G$.
If $U\ne X$, we identify the Picard groupoid of fppf
$G$-torsors on $U$ with the inductive limit of the Picard
groupoids of additive morphisms from rigidified Picard
schemes to the classifying stack of $G$.
If $U=X$, we establish an analogous equivalence
using the Picard stack of line bundles on $X$.
As an application, when $U(k)\ne\varnothing$,
we identify the abelianized Nori fundamental group of $U$
with the projective limit of the Brion fundamental groups
of the generalized Jacobians $J_{X,\mathfrak m}$.
Without assuming the existence of a $k$-rational point,
we describe the abelianized Nori fundamental gerbe of $U$
as the projective limit of the quotient stacks
of the degree-one $J_{X,\mathfrak m}$-torsors
by the profinite universal covers of $J_{X,\mathfrak m}$.
\end{abstract}

\maketitle

\section{Introduction}
Let $k$ be an arbitrary field, let $X$ be a smooth,
projective and geometrically connected curve over $k$,
and let $U$ be the complement in $X$ of a finite reduced closed subscheme $S\subset X$.
For any effective divisor $\mathfrak m$ on $X$
supported on $S$, we denote by $\Pic(X,\mathfrak m)$
the rigidified Picard scheme of $X$ with modulus
$\mathfrak m$, and by
$\varphi_{\mathfrak m}\colon U\to\Pic(X,\mathfrak m)$
the Abel--Jacobi morphism.
The following two theorems are our main results
on geometric class field theory.

\begin{theorem}[Theorem~\ref{D5}]\label{A}
Assume that $S\neq\varnothing$.
For any commutative group scheme $G$ locally of
finite type over $k$, the morphisms $\varphi_{\mathfrak m}$
induce an equivalence of Picard groupoids
\[
  \varinjlim_{\mathfrak m}
  \Hom\bigl(\Pic(X,\mathfrak m),\mathcal{B}G\bigr)
  \xrightarrow{\sim}
  \Hom(U,\mathcal{B}G),
\]
where $\mathfrak m$ runs over all nonzero effective
divisors on $X$ supported on $S$.
\end{theorem}

The assumption $S\ne\varnothing$ in Theorem~\ref{A} is necessary;
see Remark~\ref{D8}.
For the proper curve $X$, we use the Picard stack
$\mathscr{Pic}(X)$ of line bundles on $X$, together with
the canonical morphism $\varphi\colon X\to\mathscr{Pic}(X)$.
We prove the following analogue of Theorem~\ref{A}.

\begin{theorem}[Theorem~\ref{C8}]\label{B}
For any commutative group scheme $G$ locally of
finite type over $k$, the morphism $\varphi$ induces an
equivalence of Picard groupoids
\[
  \Hom\bigl(\mathscr{P}\mathit{ic}(X),\mathcal{B}G\bigr)
  \xrightarrow{\sim}
  \Hom(X,\mathcal{B}G).
\]
\end{theorem}

Theorems~\ref{A} and~\ref{B} generalize the classification theorem of Cais and Otabe
\cite[Theorem~2.1]{CO25} from algebraically closed fields
of positive characteristic to arbitrary fields and from
finite commutative group schemes to commutative group
schemes locally of finite type.
They also refine this classification to equivalences
of Picard groupoids.

The result of Cais and Otabe in turn extends classical
geometric class field theory, initiated by Lang \cite{Lan56}
and Rosenlicht \cite{Ros54,Ros57} and systematically
presented in Serre's book \cite{Ser84}.
They extend the classification of abelian coverings
in terms of \'etale isogenies of generalized Jacobians
to fppf torsors under arbitrary finite commutative
group schemes.
For smooth projective curves over algebraically closed
fields, the description of such torsors in terms of
extensions of their Jacobians follows from
\cite[Proposition~6.2.1]{Ray70}, together with duality
for isogenies \cite[Theorem~19.1]{Oor66}
and the autoduality of the Jacobian.
Cais and Otabe extend this description to open curves
using generalized Jacobians.

\begin{remark}
In classical geometric class field theory over perfect
fields, geometrically connected abelian coverings of $U$
with ramification bounded by $\mathfrak m$ are described
in terms of \'etale isogenies of the generalized Jacobian
$J_{X,\mathfrak m}$ and compatible coverings of the
degree-one $J_{X,\mathfrak m}$-torsor $J^1_{X,\mathfrak m}$
(see \cite[Chapter~VI]{Ser84}).
Our initial approach formulated the classification
in terms of pairs consisting of an extension $E$ of
$J_{X,\mathfrak m}$ by $G$ and an $E$-torsor equipped
with an equivariant morphism to $J^1_{X,\mathfrak m}$.
We subsequently observed that such pairs are equivalent
to extensions of $\operatorname{Pic}(X,\mathfrak m)$ by $G$.
This observation led to the formulation of
Theorem~\ref{A}.
We later learned that Grothendieck had already made
this observation in his letter to Serre of August~9, 1960
\cite{CS04}.
\end{remark}

As an application of Theorems~\ref{A} and~\ref{B},
we describe the maximal abelian quotient of the Nori
fundamental group \cite{Nor82} in terms of the Brion
fundamental group \cite{Bri20}, which generalizes to
arbitrary fields the Serre--Oort fundamental group
introduced by Serre \cite{Ser60} and extended by Oort
\cite{Oor66}.

Assume that $U(k)\ne\varnothing$ and fix $x_0\in U(k)$.
We denote the Nori fundamental group of $U$ based at $x_0$
by $\pi^{\mathrm N}(U,x_0)$ and the Brion fundamental group
of $J_{X,\mathfrak m}$ by $\varpi_1(J_{X,\mathfrak m})$.

\begin{theorem}[Theorem~\ref{F1}]\label{C}
There is an isomorphism of profinite group schemes
\[
\pi^{\mathrm N}(U,x_0)^{\mathrm{ab}}
\simeq
\varprojlim_{\mathfrak m}
\varpi_1(J_{X,\mathfrak m}),
\]
where $\mathfrak m$ runs over all effective divisors on $X$
supported on $S$.
\end{theorem}

This generalizes the formula of Cais and Otabe
\cite[Theorem~4.6]{CO25} from algebraically closed fields
of positive characteristic to arbitrary fields.
Their result extends the description of the maximal abelian
quotient of the Nori fundamental group of a smooth projective
curve in terms of the torsion subgroup schemes of its Jacobian
(see \cite[Remark~2]{Nor83} and cf.
\cite[Corollary~3.8]{Ant11} and
\cite[Corollary~7.2]{Lan12})
to open curves using generalized Jacobians.
It also generalizes Serre's classical description of the
maximal abelian quotient of the \'etale fundamental group
of an open curve \cite[\S5.2]{Ser61}.

To remove the assumption that $U(k)\neq\varnothing$
in Theorem~\ref{C}, we use the notion of a Nori fundamental
gerbe, introduced by Borne and Vistoli \cite{BV15}.
We denote by $\Pi^{\mathrm N}_{U/k}$ the Nori fundamental
gerbe of $U$ over $k$.
For any $\mathfrak m$, let $\widetilde J_{X,\mathfrak m}$
be the profinite universal cover of $J_{X,\mathfrak m}$,
which acts on the degree-one $J_{X,\mathfrak m}$-torsor
$J^1_{X,\mathfrak m}$ through the canonical homomorphism
$\widetilde J_{X,\mathfrak m}\to J_{X,\mathfrak m}$.
We obtain the following description of the maximal
abelian quotient of $\Pi^{\mathrm N}_{U/k}$ in terms of
the projective limit of the quotient stacks
$[J^1_{X,\mathfrak m}/\widetilde J_{X,\mathfrak m}]$.

\begin{theorem}[Theorem~\ref{F3}]\label{D}
There is an equivalence of profinite abelian gerbes
\[
\Pi^{\mathrm N,\mathrm{ab}}_{U/k}
\simeq
\varprojlim_{\mathfrak m}
\bigl[
J^1_{X,\mathfrak m}/\widetilde J_{X,\mathfrak m}
\bigr],
\]
where $\mathfrak m$ runs over all effective divisors on $X$
supported on $S$.
\end{theorem}

Theorem~\ref{D} is a base-point-free analogue of Theorem~\ref{C}.
A base point $x_0\in U(k)$ and its images
$\varphi_{\mathfrak m}(x_0)$ give compatible neutralizations
$\Pi^{\mathrm N,\mathrm{ab}}_{U/k}
\simeq\mathcal B(\pi^{\mathrm N}(U,x_0)^{\mathrm{ab}})$ and
$[J^1_{X,\mathfrak m}/\widetilde J_{X,\mathfrak m}]
\simeq\mathcal B(\varpi_1(J_{X,\mathfrak m}))$.
Under these neutralizations, the equivalence in
Theorem~\ref{D} yields the isomorphism in Theorem~\ref{C}.

\begin{remark}\label{rem:intro-related-work}
\leavevmode
\begin{enumerate}
\renewcommand{\labelenumi}{\textup{(\arabic{enumi})}}

\item
Using Picard stacks and Cartier duality, Campbell and Hayash
establish a generalized Albanese property for
$\mathcal B\mathbf G_m$-extendable maps into
$1$-reflexive commutative group stacks
\cite[Corollary~2.2.1.1]{CH21}.
For classifying stacks of constant finite abelian groups,
they remove the extendability condition and recover
geometric class field theory with arbitrary ramification
\cite[Theorem~2.4.1 and Corollary~2.4.1.1]{CH21}.
In the proper case, the extendability condition is automatic,
so Theorem~\ref{B} follows from their generalized Albanese
property whenever $\mathcal BG$ is $1$-reflexive.
Our Theorems~\ref{A} and~\ref{B} apply to arbitrary commutative
group schemes locally of finite type over $k$,
without assuming that $\mathcal BG$ is $1$-reflexive.

\item
In his 1974 letter to Serre, Deligne formulated geometric
class field theory for torsors under commutative algebraic
groups over an algebraically closed field, treating both
proper and open curves, and sketched a proof
\cite[Appendix, \S e, no.~5]{BE01}.
He also pointed out that it is essential to use the
Picard stack of line bundles in the proper case
\cite[Appendix, \S e, no.~6(1)]{BE01}.
Theorems~\ref{A} and~\ref{B} establish this formulation
as equivalences of Picard groupoids over arbitrary
base fields, with coefficients in commutative group
schemes locally of finite type.

\end{enumerate}
\end{remark}

\section*{Acknowledgements.}
The author is deeply grateful to Shusuke Otabe
for his guidance, many helpful discussions, and valuable
comments throughout this work.
He also thanks Sho Tanimoto for his support
and Bryden Cais and Lei Zhang for their comments
and suggestions on the manuscript.
The author thanks Takashi Hara and Hiroshi Sakata
for the opportunities to present this work at the
33rd Number Theory Summer School and the Number
Theory Seminar at Waseda University, respectively.

This work was partially supported by JSPS KAKENHI
Grant Number JP24K16894.

\section*{Notation and conventions}

\begin{itemize}
\item Throughout this paper, $k$ denotes an arbitrary field,
and all $k$-algebras are assumed to be commutative and unital.
For a finite-dimensional $k$-algebra $B$,
$\operatorname{Res}_{B/k}$ denotes Weil restriction along
$\operatorname{Spec}B\to\operatorname{Spec}k$.

\item A $k$-group means a commutative group scheme over $k$,
and a profinite $k$-group is a projective limit of
finite $k$-groups.
For a $k$-group $G$ locally of finite type, we write
$G^0$ for its identity component and
$G^{\text{\'et}}:=G/G^0$ for its étale group of components.
For a morphism $f\colon Y\to G$ from a $k$-scheme $Y$
to a $k$-group $G$ and a fixed point $y_0\in Y(k)$,
we write $\widetilde f$ for the morphism
$y\mapsto f(y)-f(y_0)$.

\item By a fibered category, we mean a category fibered
in groupoids. Unless otherwise specified, the base
category is $\mathrm{Sch}/k$.
When convenient, we identify schemes with their functors
of points and presheaves of sets with the corresponding
fibered categories.
For fibered categories, $\Hom$ denotes the groupoid
of morphisms and $2$-isomorphisms over the base.
For a fibered category $\mathcal X$ and a $k$-scheme $T$,
we write $\mathcal X_T=(\mathrm{Sch}/T)
\times_{\mathrm{Sch}/k}\mathcal X$ for its base change to $T$,
and put $\mathcal X_A=\mathcal X_{\operatorname{Spec}A}$
for a $k$-algebra $A$.
Unless another category is specified, $\operatorname{Ext}^1$
denotes the group of extensions in the category of
abelian fppf sheaves.

\item 
All group actions are on the right.
For an action of an fpqc sheaf of groups $H$ on an fpqc
sheaf of sets $Y$, we write $[Y/H]$ for its fpqc quotient
stack; see \cite[(2.4.2) and (9.5)]{LMB}.
For a group scheme $G$ over $k$, we write $\mathcal BG$
for its fppf classifying stack if $G$ is locally of finite
type and for its fpqc classifying stack otherwise.
For affine group schemes of finite type, the two
classifying stacks are canonically equivalent;
see \cite[Tags~0245 and~0CQJ]{StacksProject}.
For a homomorphism $f\colon G\to H$ between $k$-groups
locally of finite type or between profinite $k$-groups,
we write $\mathcal Bf\colon\mathcal BG\to\mathcal BH$
for the morphism induced by extension of structure group.

\end{itemize}

\section{Universal property of Abel-Jacobi morphisms}
\label{U}
Throughout this section, $G$ denotes a $k$-group
locally of finite type.
Let $X$ be a smooth, projective, and geometrically
connected curve over $k$, let $S$ be a finite reduced
closed subscheme of $X$, and put $U=X\setminus S$.
Let $I_S$ be the set of nonzero effective divisors
$\mathfrak m$ on $X$ with
$\operatorname{Supp}(\mathfrak m)\subset S$
if $S\neq\varnothing$, and set $I_S=\{0\}$ otherwise.
Endowed with the order $\mathfrak m\leq\mathfrak n$
whenever $\mathfrak n-\mathfrak m$ is effective,
$I_S$ is a small filtered poset.
For any field extension $K/k$, the divisors
$\mathfrak m_K$ with $\mathfrak m\in I_S$ and
$\operatorname{Supp}(\mathfrak m)=S$ are cofinal
in $I_{(S_K)_{\mathrm{red}}}$, since any element of
$I_{(S_K)_{\mathrm{red}}}$ is bounded above by
$(rS)_K$ for some integer $r\geq1$.
We call each element of $I_S$ a \emph{modulus}.

For any nonzero modulus $\mathfrak m\in I_S$,
let $\operatorname{Pic}(X,\mathfrak m)$ be the
presheaf of abelian groups on the category of
$k$-schemes given by
\[
\operatorname{Pic}(X,\mathfrak m)(T):=
\left\{
(\mathcal L,\tau)
\ \middle|\
\begin{array}{l}
\mathcal L\text{ is a line bundle on }X_T,\\
\tau\colon\mathcal O_{\mathfrak m_T}
\xrightarrow{\sim}\mathcal L|_{\mathfrak m_T}
\end{array}
\right\}/\simeq
\]
for any $k$-scheme $T$.
Let $\Pic(X,0)$ denote the Picard scheme of $X$
over $k$ (see \cite[\S9.3, Theorem~1]{BLR90}).
For any nonzero $\mathfrak m\in I_S$, the natural
homomorphism $\Pic(X,\mathfrak m)\to\Pic(X,0)$
is a torsor under a smooth affine $k$-group by
\cite[\S8.1, Proposition~11]{BLR90}.
Thus, for any $\mathfrak m\in I_S$,
$\Pic(X,\mathfrak m)$ is represented by a smooth
separated $k$-group locally of finite type, which
we call the \emph{rigidified Picard scheme} of $X$
with modulus $\mathfrak m$.

For $n\in\mathbf Z$, let $\operatorname{Pic}(X,0)^n$
be the degree-$n$ component of $\operatorname{Pic}(X,0)$.
For any nonzero modulus $\mathfrak m\in I_S$,
let $\operatorname{Pic}(X,\mathfrak m)^n$ be its
inverse image under the natural morphism
$\operatorname{Pic}(X,\mathfrak m)\to
\operatorname{Pic}(X,0)$.
For any $\mathfrak m\in I_S$, we have the degree
decomposition into open and closed subschemes
\[
\operatorname{Pic}(X,\mathfrak m)
=\coprod_{n\in\mathbf Z}\operatorname{Pic}(X,\mathfrak m)^n,
\]
and each $\operatorname{Pic}(X,\mathfrak m)^n$
is an fppf $\operatorname{Pic}(X,\mathfrak m)^0$-torsor
under tensor product.

We write $J_{X,\mathfrak m}:=\Pic(X,\mathfrak m)^0$
and $J^1_{X,\mathfrak m}:=\Pic(X,\mathfrak m)^1$.
We call $J_{X,\mathfrak m}$ the \emph{generalized Jacobian}
of $X$ with modulus $\mathfrak m$.
For any nonzero $\mathfrak m\in I_S$, let
$X_{\mathfrak m}$ be the curve obtained from $X$
by pinching $\mathfrak m$ to a $k$-rational point
(see \cite[Th\'eor\`eme~5.4]{Fer03}).
By \cite[Lemma~2.2]{Bri15},
$\Pic(X,\mathfrak m)$ is canonically isomorphic
to the Picard scheme of $X_{\mathfrak m}$.
In particular, when $k$ is perfect,
$J_{X,\mathfrak m}$ is canonically isomorphic over $k$
to the classical generalized Jacobian of $X$ with
modulus $\mathfrak m$ constructed by Serre
(see \cite[Chapter~V, \S1, no.~6 and \S4, no.~22]{Ser84}).

For nonzero moduli $\mathfrak m,\mathfrak n\in I_S$
with $\mathfrak m\leq\mathfrak n$, restriction along
$\mathfrak m_T\hookrightarrow\mathfrak n_T$ defines
a transition homomorphism
$r_{\mathfrak n,\mathfrak m}\colon
\operatorname{Pic}(X,\mathfrak n)\to
\operatorname{Pic}(X,\mathfrak m)$,
given by $(\mathcal L,\tau)\mapsto
(\mathcal L,\tau|_{\mathfrak m_T})$.
For any nonzero $\mathfrak m\in I_S$ and any
$k$-scheme $T$, a point $x\in U(T)$ determines
a section of $X_T\to T$ whose image, also denoted
by $x$, is a relative effective Cartier divisor
of degree one disjoint from $\mathfrak m_T$.
The canonical section of $\mathcal O_{X_T}(x)$
restricts to an isomorphism
$\tau_x\colon\mathcal O_{\mathfrak m_T}
\xrightarrow{\sim}\mathcal O_{X_T}(x)|_{\mathfrak m_T}$,
giving the canonical morphism
\[
\varphi_{\mathfrak m}\colon
U\longrightarrow\operatorname{Pic}(X,\mathfrak m),
\qquad
x\longmapsto(\mathcal O_{X_T}(x),\tau_x),
\]
which factors through $J^1_{X,\mathfrak m}$.
Let $\varphi_0\colon X\to\Pic(X,0)$ be the
canonical morphism constructed in
\cite[\S10.3, p.~312]{BLR90}.
We call these morphisms \emph{Abel--Jacobi morphisms}.

Precomposition with $\varphi_{\mathfrak m}$ defines
a homomorphism
\[
\Hom(\operatorname{Pic}(X,\mathfrak m),G)
\longrightarrow\Hom(U,G).
\]
These homomorphisms are compatible with precomposition
with $r_{\mathfrak n,\mathfrak m}$ and hence induce
a homomorphism
\begin{equation}\label{S}
\varinjlim_{\mathfrak m\in I_S}
\Hom(\operatorname{Pic}(X,\mathfrak m),G)
\longrightarrow\Hom(U,G).
\end{equation}

\begin{proposition}
\label{A1}
The homomorphism \eqref{S} is an isomorphism.
\end{proposition}

To prove Proposition~\ref{A1}, we first establish the following lemma.

\begin{lemma}\label{A12}
For any $\mathfrak m\in I_S$ with
$\operatorname{Supp}(\mathfrak m)=S$
and any
$k$-scheme $T$, the morphism $\varphi_{\mathfrak m,T}$ induces an injective homomorphism
\[
\Hom_T
\bigl(\Pic(X,\mathfrak m)_T,G_T\bigr)
\longrightarrow
\Hom(U_T,G_T).
\]
\end{lemma}

\begin{proof}
For $n\geq1$, let $U^n$ denote the $n$-fold fiber
product of $U$ over $k$, let
$\operatorname{pr}_i\colon U^n\to U$ denote the $i$th
projection, and let $\mathfrak S_n$ be the symmetric
group on $n$ letters acting on $U^n$ by permuting
the factors.
The group law on $\Pic(X,\mathfrak m)$ defines
a $\mathfrak S_n$-invariant morphism
$
\varphi_{\mathfrak m}^n
:=
\sum_{i=1}^n
\varphi_{\mathfrak m}\circ\operatorname{pr}_i
\colon
U^n\longrightarrow\Pic(X,\mathfrak m)^n
$,
which factors uniquely through the quotient morphism
$q^n\colon U^n\to U^n/\mathfrak S_n$ as
\[
\overline{\varphi}_{\mathfrak m}^n\colon
U^n/\mathfrak S_n
\longrightarrow\Pic(X,\mathfrak m)^n.
\]
The quotient $U^n/\mathfrak S_n$ parametrizes relative
effective Cartier divisors of degree $n$ on $U$,
and $q^n$ is faithfully flat by
\cite[Expos\'e~XVII, proof of Proposition~6.3.9, b)]{SGA4-III}.

Let $h\colon\Pic(X,\mathfrak m)_T\to G_T$ be a
homomorphism such that $h\circ\varphi_{\mathfrak m,T}=0$.
Choose $n\geq1$ sufficiently large that
$\overline{\varphi}_{\mathfrak m}^n$ is faithfully flat.
For $\mathfrak m\neq0$, this follows from
\cite[Proposition~4.14]{Gui19},
and for $\mathfrak m=0$, from
\cite[Tag~0BA0, (5)]{StacksProject} after base change
to an algebraic closure.
Since
$
h\circ\overline{\varphi}_{\mathfrak m,T}^n\circ q_T^n
=
h\circ\varphi_{\mathfrak m,T}^n
=
\sum_{i=1}^n
h\circ\varphi_{\mathfrak m,T}\circ\operatorname{pr}_{i,T}
=0
$,
we have $h|_{\Pic(X,\mathfrak m)^n_T}=0$.
Since $U_T\to T$ admits sections fppf locally,
it suffices to consider $T$-schemes $V$ with
$U_T(V)\neq\varnothing$.
For $d\in\mathbb Z$ and
$\xi\in\operatorname{Pic}(X,\mathfrak m)^d_T(V)$,
choose $x\in U_T(V)$.
Then $\xi+(n-d)\varphi_{\mathfrak m,T}(x)$ lies in
$\operatorname{Pic}(X,\mathfrak m)^n_T(V)$.
Since $h|_{\operatorname{Pic}^n(X,\mathfrak m)_T}=0$
and $h\circ\varphi_{\mathfrak m,T}=0$,
we obtain $h(\xi)=0$.
\end{proof}

\begin{proof}[Proof of Proposition \ref{A1}]
By Lemma~\ref{A12} and cofinality, it remains to prove
that \eqref{S} is surjective, so let $f\colon U\to G$
be a morphism, fix an algebraic closure $\bar k$ of $k$,
and choose $x_0\in U(\bar k)$.
Since $U_{\bar k}$ is reduced and connected and
$\widetilde f_{\bar k}(x_0)=0$, the morphism
$\widetilde f_{\bar k}\colon U_{\bar k}\to G_{\bar k}$
factors through $(G_{\bar k}^0)_{\mathrm{red}}$,
which is a smooth connected $\bar k$-group of finite type.
By the Albanese and Rosenlicht--Serre universal
properties \cite[Chapter~I, Theorems~1 and~2,
and Chapter~V, Section~2]{Ser84} and cofinality,
there exist $\mathfrak m\in I_S$ with
$\operatorname{Supp}(\mathfrak m)=S$
and a homomorphism
$h_{\bar k}\colon
J_{X_{\bar k},\mathfrak m_{\bar k}}\to G_{\bar k}$
such that
$h_{\bar k}\circ\widetilde\varphi_{\mathfrak m_{\bar k}}
=\widetilde f_{\bar k}$.
Since $\varphi_{\mathfrak m,\bar k}(x_0)$ has degree one,
the formula
\[
\alpha_{\bar k}\colon
\Pic(X,\mathfrak m)_{\bar k}\longrightarrow G_{\bar k},
\quad
\xi\longmapsto
h_{\bar k}\bigl(
\xi-(\deg\xi)\varphi_{\mathfrak m,\bar k}(x_0)
\bigr)+(\deg\xi)f_{\bar k}(x_0)
\]
defines a homomorphism satisfying
$\alpha_{\bar k}\circ\varphi_{\mathfrak m,\bar k}
=f_{\bar k}$.

Let $p_1,p_2\colon
\operatorname{Spec}(\bar k\otimes_k\bar k)
\to\operatorname{Spec}\bar k$
be the two projections.
Since
$(p_1^*\alpha_{\bar k})\circ
\varphi_{\mathfrak m,\bar k\otimes_k\bar k}
=(p_2^*\alpha_{\bar k})\circ
\varphi_{\mathfrak m,\bar k\otimes_k\bar k}$,
Lemma~\ref{A12} gives
$p_1^*\alpha_{\bar k}=p_2^*\alpha_{\bar k}$.
By fpqc descent for morphisms of schemes
\cite[Tag~023Q]{StacksProject},
$\alpha_{\bar k}$ descends to a homomorphism
$\alpha\colon\Pic(X,\mathfrak m)\to G$
satisfying $\alpha\circ\varphi_{\mathfrak m}=f$.
\end{proof}

For any $\mathfrak m\in I_S$, pullback along
$\varphi_{\mathfrak m}$ defines a homomorphism
of abelian groups
\[
\operatorname{Ext}^1
\bigl(\Pic(X,\mathfrak m),G\bigr)
\longrightarrow H^1_{\mathrm{fppf}}(U,G).
\]
These homomorphisms are compatible with transition homomorphisms given by pullback
along $r_{\mathfrak n,\mathfrak m}$ and hence induce a homomorphism of abelian groups
\begin{equation}\label{S1}
\varinjlim_{\mathfrak m\in I_S}
\operatorname{Ext}^1
\bigl(\Pic(X,\mathfrak m),G\bigr)
\longrightarrow H^1_{\mathrm{fppf}}(U,G).
\end{equation}

\begin{corollary}\label{A2}
The homomorphism \eqref{S1}
is injective.
\end{corollary}
\begin{proof}
Let $\mathfrak m\in I_S$, and let
$
0\longrightarrow G\longrightarrow P
\xrightarrow{\pi}\Pic(X,\mathfrak m)
\longrightarrow 0
$
be an extension of abelian fppf sheaves whose pullback
along $\varphi_{\mathfrak m}$ is a trivial $G$-torsor on $U$.
Choose a morphism $s\colon U\to P$ satisfying
$\pi\circ s=\varphi_{\mathfrak m}$.
Since $\pi$ is a $G$-torsor, fppf descent and
\cite[Tag~0B8F]{StacksProject} show that $P$ is represented
by a $k$-group locally of finite type.
By Proposition~\ref{A1} applied to $P$ and cofinality, there exist
$\mathfrak n\geq\mathfrak m$ with
$\operatorname{Supp}(\mathfrak n)=S$ and a homomorphism
$
t\colon\Pic(X,\mathfrak n)\longrightarrow P
$
such that $t\circ\varphi_{\mathfrak n}=s$.
Consequently,
$
(\pi\circ t)\circ\varphi_{\mathfrak n}
=\pi\circ s
=\varphi_{\mathfrak m}
=r_{\mathfrak n,\mathfrak m}\circ\varphi_{\mathfrak n}
$,
and Lemma~\ref{A12} gives
$\pi\circ t=r_{\mathfrak n,\mathfrak m}$,
so that the pullback exact sequence
$
0\longrightarrow G\longrightarrow
\Pic(X,\mathfrak n)
\times_{\Pic(X,\mathfrak m)}P
\xrightarrow{\operatorname{pr}_1}
\Pic(X,\mathfrak n)
\longrightarrow0
$
splits.
\end{proof}

\section{Picard groupoids and Picard stacks}

By a \emph{Picard groupoid}, we mean a strictly
commutative Picard category in the sense of
\cite[Expos\'e~XVIII, D\'efinition~1.4.2]{SGA4-III}.
For a Picard groupoid $\mathcal P$, we denote its
unit object by $\mathbf0$ and define the abelian groups
\[
\pi_0(\mathcal P)
:= \{\text{isomorphism classes of objects of }\mathcal P\},
\qquad
\pi_1(\mathcal P)
:= \{\text{automorphisms of }0\text{ in }\mathcal P\}.
\]

Let $\mathcal C$ be a site.
By a \emph{Picard stack} on $\mathcal C$, we mean a
strictly commutative Picard stack in the sense of
\cite[Expos\'e~XVIII, 1.4.5]{SGA4-III}.
For a Picard stack $\mathscr P$ on $\mathcal C$,
we define the sheaves of abelian groups
\[
\underline{\pi}_0(\mathscr P):=
\bigl(U\mapsto\pi_0(\mathscr P(U))\bigr)^\#,
\qquad
\underline{\pi}_1(\mathscr P):=
\bigl(U\mapsto\pi_1(\mathscr P(U))\bigr),
\]
where $(-)^\#$ denotes sheafification on $\mathcal C$.
A Picard stack $\mathscr P$ is called \emph{discrete}
if $\underline{\pi}_1(\mathscr P)=0$.

For Picard stacks, the terms \emph{additive morphism}
and \emph{additive $2$-isomorphism} are understood in
the sense of
\cite[Expos\'e~XVIII, 1.4.6]{SGA4-III}.
An additive morphism $F\colon\mathscr P\to\mathscr Q$
induces homomorphisms
\[
\underline{\pi}_i(F)\colon
\underline{\pi}_i(\mathscr P)\longrightarrow
\underline{\pi}_i(\mathscr Q)
\qquad(i=0,1).
\]
The homomorphism $\underline{\pi}_0(F)$ is induced
by $F$ on isomorphism classes in the fibers via
sheafification, and $\underline{\pi}_1(F)(U)$ is
given by
$\alpha\mapsto u_{F_U}\circ F_U(\alpha)\circ u_{F_U}^{-1}$,
where $F_U\colon\mathscr P(U)\to\mathscr Q(U)$
is the additive functor induced by $F$ on the
fibers over $U$ and
$u_{F_U}\colon F_U(\mathbf0)\xrightarrow{\sim}\mathbf0$
is the canonical isomorphism determined by
the additive structure of $F_U$.

Consider the \emph{one-point site} whose underlying
category has a single object $\ast$ and only its
identity morphism, endowed with the trivial topology.
A Picard stack on this site can be identified with
a Picard groupoid, and additive morphisms and additive
$2$-isomorphisms correspond to \emph{additive functors}
and \emph{additive natural isomorphisms}, respectively.
Under this identification, we have
$\pi_i(\mathcal P)=\underline{\pi}_i(\mathcal P)(\ast)$
for $i=0,1$, and for any additive functor
$F\colon\mathcal P\to\mathcal Q$ we put
$\pi_i(F):=\underline{\pi}_i(F)(\ast)$.

Let $\mathcal D$ be the derived category of abelian
sheaves on $\mathcal C$.
For $K\in\mathcal D$ and $j\in\mathbf Z$, write
$H^j(K)$ for its $j$th cohomology sheaf, and let
$\mathcal D^{[-1,0]}$ denote the full subcategory
of $\mathcal D$ consisting of objects $K$ such that
$H^j(K)=0$ for $j\notin\{-1,0\}$.
We regard an abelian sheaf $G$ as a complex
concentrated in degree $0$ and write $[n]$
for the cohomological shift functor on $\mathcal D$
for $n\in\mathbf Z$.

For a Picard stack $\mathscr P$ on $\mathcal C$,
let $\mathscr P^\flat\in\mathcal D^{[-1,0]}$
denote the corresponding object under Deligne's
equivalence, and for an additive morphism
$F\colon\mathscr P\to\mathscr Q$, let
$F^\flat\colon\mathscr P^\flat\to\mathscr Q^\flat$
denote the corresponding morphism as in
\cite[Expos\'e~XVIII, Proposition~1.4.15]{SGA4-III}.
Under this equivalence, the natural isomorphisms
$H^{-i}(\mathscr P^\flat)\simeq
\underline{\pi}_i(\mathscr P)$
identify $H^{-i}(F^\flat)$ with
$\underline{\pi}_i(F)$ for $i=0,1$.
This immediately yields the following lemma.

\begin{lemma}\label{B1}
Let $F\colon\mathscr P\to\mathscr Q$ be an additive morphism
between Picard stacks on a site $\mathcal C$.
Then $F$ is an equivalence of Picard stacks
if and only if both $\underline{\pi}_0(F)$ and
$\underline{\pi}_1(F)$ are isomorphisms.
\end{lemma}

The following lemma follows immediately from Lemma~\ref{B1}.

\begin{lemma}\label{B2}
Let $F\colon\mathcal P\to\mathcal Q$ be an additive functor
between Picard groupoids.
Then $F$ is an equivalence of Picard groupoids
if and only if both $\pi_0(F)$ and $\pi_1(F)$ are isomorphisms.
\end{lemma}

For Picard stacks $\mathscr P$ and $\mathscr Q$,
we denote by $\Hom(\mathscr P,\mathscr Q)$ the
Picard groupoid of additive morphisms and additive
$2$-isomorphisms, whose unit object is the zero
morphism, which is
fiberwise the constant functor with value the
unit object.
For a sheaf of groups $G$ on $\mathcal C$, we write
$\mathcal BG$ for the classifying stack of $G$ on
$\mathcal C$.

\begin{lemma}\label{B3}
For any Picard stack $\mathscr P$ on $\mathcal C$
and any abelian sheaf $G$ on $\mathcal C$, there are
natural isomorphisms of abelian groups
\[
\pi_i\Hom(\mathscr P,\mathcal{B}G)
\xrightarrow{\sim}
\Hom(\mathscr P^\flat,G[1-i]),
\qquad i=0,1.
\]
\end{lemma}
\begin{proof}
For $i=0$, the assertion follows from Deligne's
equivalence and the identification
$(\mathcal BG)^\flat\simeq G[1]$.
For $i=1$, let $\eta$ be an additive automorphism
of the zero morphism $\mathscr P\to\mathcal BG$.
For any $U\in\mathcal C$ and $x\in\mathscr P(U)$,
the component $\eta_x$ is an automorphism of the
trivial $G$-torsor and hence corresponds to an
element of $G(U)$.
By naturality and additivity, the assignment
$x\mapsto\eta_x$ induces a homomorphism
$\bar\eta:\underline{\pi}_0(\mathscr P)\to G$.
Conversely, any such homomorphism defines an
additive automorphism of the zero morphism.
This gives an isomorphism of abelian groups
$
\pi_1\Hom(\mathscr P,\mathcal BG)
\xrightarrow{\sim}
\Hom(\underline{\pi}_0(\mathscr P),G)
$.
Applying $\Hom(-,G)$ to the canonical truncation
triangle
\[
H^{-1}(\mathscr P^\flat)[1]
\longrightarrow \mathscr P^\flat
\longrightarrow H^0(\mathscr P^\flat)
\longrightarrow H^{-1}(\mathscr P^\flat)[2]
\]
and using
$\Hom(H^{-1}(\mathscr P^\flat)[r],G)=0$
for $r=1,2$, we obtain an isomorphism
$
\Hom(H^0(\mathscr P^\flat),G)
\xrightarrow{\sim}
\Hom(\mathscr P^\flat,G)
$.
Together with
$H^0(\mathscr P^\flat)\simeq
\underline{\pi}_0(\mathscr P)$,
this gives the desired isomorphism for $i=1$.
All these identifications are natural in
$\mathscr P$ and $G$.
\end{proof}

For $Y\in\mathcal C$, let $\mathbf Z[Y]$ denote the
sheafification of the presheaf that assigns to
$T\in\mathcal C$ the free abelian group on
$\Hom(T,Y)$.
For any abelian sheaf $G$ on $\mathcal C$, the natural
identification
$\Hom(\mathbf Z[Y],G)
\simeq G(Y)$ induces natural isomorphisms
$\Hom(\mathbf Z[Y],G[n])\simeq H^n(Y,G)$
for $n\geq0$, where $H^n(Y,-)$ denotes the $n$th
right derived functor of $G\mapsto G(Y)$ as in
\cite[Tag~01FT]{StacksProject}.
By \cite[Expos\'e~XVIII, 1.4.24]{SGA4-III},
an object $a\in\mathscr P(Y)$ determines a morphism
$a^\flat\colon\mathbf Z[Y]\to\mathscr P^\flat$.

\begin{lemma}\label{B4}
Let $\mathscr P$ be a Picard stack on $\mathcal C$, and let
$0\to G_1\xrightarrow{u}G_2\xrightarrow{v}G_3\to0$
be an exact sequence of abelian sheaves on $\mathcal C$.
Let $\delta\colon G_3\to G_1[1]$ be the connecting
morphism in the associated distinguished triangle
$G_1\xrightarrow{u}G_2\xrightarrow{v}G_3
\xrightarrow{\delta}G_1[1]$.
For any $Y\in\mathcal C$, any $a\in\mathscr P(Y)$,
and any integer $n\geq0$, there is a commutative
diagram of abelian groups with exact rows:
\[
\vcenter{\hbox{%
\resizebox{\linewidth}{!}{%
\begin{tikzcd}[
  ampersand replacement=\&,
  column sep=3.2em,
  row sep=2em,
  cells={font=\small,inner xsep=1pt},
  labels={font=\footnotesize}
]
\Hom(\mathscr P^\flat,G_1[n])
  \arrow[r, "{u[n]\circ-}"]
  \arrow[d]
\&
\Hom(\mathscr P^\flat,G_2[n])
  \arrow[r, "{v[n]\circ-}"]
  \arrow[d]
\&
\Hom(\mathscr P^\flat,G_3[n])
  \arrow[r, "{\delta[n]\circ-}"]
  \arrow[d]
\&
\Hom(\mathscr P^\flat,G_1[n+1])
  \arrow[d]
\\
H^n(Y,G_1)
  \arrow[r, "u_*"']
\&
H^n(Y,G_2)
  \arrow[r, "v_*"']
\&
H^n(Y,G_3)
  \arrow[r, "\partial_Y^n"']
\&
H^{n+1}(Y,G_1),
\end{tikzcd}%
}%
}}
\]
where $\partial_Y^n$ is the connecting homomorphism
of the cohomology long exact sequence and the
vertical arrows are induced by precomposition with
$a^\flat$. 
\end{lemma}
\begin{proof}
Applying
$\Hom(\mathscr P^\flat,-)$
and
$\Hom(\mathbf Z[Y],-)$
to the distinguished triangle associated with the
given short exact sequence yields two long exact
sequences.
Precomposition with $a^\flat$ gives a morphism
between them, since it commutes with postcomposition.
Under the natural identifications
$\Hom(\mathbf Z[Y],G_j[n])
\simeq H^n(Y,G_j)$, the second sequence is the
cohomology long exact sequence, and postcomposition
with $\delta[n]$ corresponds to $\partial_Y^n$.
This gives the asserted commutative diagram
with exact rows.
\end{proof}

\section{Geometric class field theory for proper curves}
\label{P}
Throughout this section, $G$ denotes a $k$-group
locally of finite type.
Recall from Section~\ref{U} that $\operatorname{Pic}(X,0)$
is the Picard scheme of $X$ over $k$ and
$\varphi_0\colon X\to\operatorname{Pic}(X,0)$
is the Abel--Jacobi morphism.
On the fppf site over $k$, let $\mathscr{P}ic(X)$ denote
the Picard stack whose fibre $\mathscr{P}ic(X)(T)$
over any $k$-scheme $T$ is the groupoid of line bundles
on $X_T$ and their isomorphisms.
The assignment $x\mapsto\mathcal O_{X_T}(x)$ defines
a canonical morphism
$\varphi\colon X\to\mathscr{P}ic(X)$
(see \cite[Expos\'e~XVIII, 1.5.1]{SGA4-III}).
Passing to isomorphism classes and fppf sheafification
defines a canonical additive morphism
$c_0\colon\mathscr{P}ic(X)\to\Pic(X,0)$
such that $c_0\circ\varphi=\varphi_0$.
The morphism $\varphi$ defines an additive functor
\[
\Phi_G^0\colon
\Hom(\mathscr{P}ic(X),\mathcal{B}G)
\longrightarrow
\Hom(X,\mathcal{B}G).
\]
The induced homomorphisms on $\pi_0$ and $\pi_1$
are identified with
\begin{align}
\pi_0(\Phi_G^0)\colon&
\pi_0\Hom(\mathscr{P}ic(X),\mathcal{B}G)
\longrightarrow H^1_{\mathrm{fppf}}(X,G),
\label{P0}\\
\pi_1(\Phi_G^0)\colon&
\Hom(\Pic(X,0),G)
\xrightarrow{\sim}\Hom(X,G).
\label{P1}
\end{align}
The second identification follows from
Lemma~\ref{B3} with $i=1$ and the canonical isomorphism
$H^0(\mathscr{Pic}(X)^\flat)
\simeq\underline{\pi}_0(\mathscr{Pic}(X))
\simeq\operatorname{Pic}(X,0)$.
By Proposition~\ref{A1}, $\pi_1(\Phi_G^0)$ is an
isomorphism.

\begin{lemma}\label{C1}
If $\Hom(\mathbf G_m,G)=0$,
the morphism $c_0$ induces an equivalence
of Picard groupoids
\[
\Hom(\Pic(X,0),\mathcal{B}G)
\xrightarrow{\sim}
\Hom(\mathscr{P}ic(X),\mathcal{B}G).
\]
\end{lemma}

\begin{proof}
We have
$H^{-1}(\mathscr{P}ic(X)^\flat)\simeq\mathbf G_m$,
$H^0(\mathscr{P}ic(X)^\flat)\simeq\Pic(X,0)$,
and $c_0$ corresponds to the canonical truncation morphism
$\mathscr{P}ic(X)^\flat\to H^0(\mathscr{P}ic(X)^\flat)$.
Thus the canonical truncation triangle
\cite[Tag~08J5]{StacksProject} takes the form
$
\mathbf G_m[1]
\longrightarrow \mathscr{P}ic(X)^\flat
\xrightarrow{c_0^\flat} \Pic(X,0)
\longrightarrow \mathbf G_m[2]
$.
For $i=0,1$, applying
$\Hom(-,G[1-i])$
gives an exact sequence
\[
\begin{aligned}
\Hom(\mathbf G_m,G[-1-i])
&\longrightarrow
\Hom
  (\Pic(X,0),G[1-i])
\\
&\longrightarrow
\Hom
  (\mathscr{P}ic(X)^\flat,G[1-i])
\\
&\longrightarrow
\Hom(\mathbf G_m,G[-i]).
\end{aligned}
\]
Since $\mathbf G_m$ and $G$ are concentrated in
degree~$0$, we have $\Hom(\mathbf G_m,G[j])=0$
for $j<0$ by \cite[Tag~06XS, (2)]{StacksProject}
and for $j=0$ by hypothesis.
The two outer terms therefore vanish for $i=0,1$,
so $c_0^\flat$ induces isomorphisms
\[
\Hom
  (\Pic(X,0),G[1-i])
\xrightarrow{\sim}
\Hom
  (\mathscr{P}ic(X)^\flat,G[1-i]).
\]
By the naturality of the isomorphisms in Lemma~\ref{B3},
these are the maps on $\pi_i$ induced by $c_0$,
so the assertion follows from Lemma~\ref{B2}.
\end{proof}

\begin{lemma}\label{C2}
For any affine $k$-group $H$ of finite type, there exists an exact sequence
\[
0\longrightarrow H\longrightarrow
\operatorname{Res}_{B/k}\mathbf G_{m,B}
\longrightarrow Q\longrightarrow0,
\]
where $B$ is a finite-dimensional $k$-algebra,
and $Q$ is an affine $k$-group of finite type.
\end{lemma}

\begin{proof}
By \cite[Theorem~4.9]{Mil17}, choose a faithful
finite-dimensional representation
$H\hookrightarrow\operatorname{GL}(V)$,
and write its universal matrix as
$\rho=\sum_i a_i\otimes f_i
\in\operatorname{End}(V)\otimes_k k[H]$,
where the $f_i$ are linearly independent over $k$.
Since $H$ is commutative, the two pullbacks of $\rho$
to $H\times_k H$ commute, so
$\sum_{i,j}(a_i a_j-a_j a_i)\otimes f_i\otimes f_j=0$,
and the linear independence of the $f_i\otimes f_j$
gives $a_i a_j=a_j a_i$ for all $i,j$.
Thus
$B:=k[a_i]\subset\operatorname{End}(V)$
is a finite-dimensional $k$-algebra.
By the Cayley--Hamilton theorem, we have
$\rho\in(B\otimes_k k[H])^\times$,
so $H\hookrightarrow\operatorname{GL}(V)$ factors
through the natural monomorphism
$\operatorname{Res}_{B/k}\mathbf G_{m,B}
\to\operatorname{GL}(V)$.
Consequently, the induced homomorphism
$H\to\operatorname{Res}_{B/k}\mathbf G_{m,B}$
is a closed immersion.
By \cite[Proposition~5.18]{Mil17}, the quotient
$Q:=(\operatorname{Res}_{B/k}\mathbf G_{m,B})/H$
is an affine $k$-group of finite type.
\end{proof}

\begin{proposition}\label{C3}
For any affine $k$-group $H$ of finite type,
$\pi_0(\Phi_H^0)$ is an isomorphism.
\end{proposition}

To prove Proposition~\ref{C3}, we first establish the following lemma.

\begin{lemma}\label{lem:weil-restriction-torsors}
Let $B$ be a finite-dimensional $k$-algebra,
put $R:=\operatorname{Res}_{B/k}\mathbf G_{m,B}$, and let
$e\colon R_B\to\mathbf G_{m,B}$ be the homomorphism
corresponding to $\operatorname{id}_R$ under the adjunction
of Weil restriction.
For any Picard stack $\mathscr P$ over $k$ and any $k$-scheme $T$,
the assignment $F\mapsto\mathcal{B}e\circ F_B$ induces natural
equivalences of Picard groupoids
\begin{equation}\label{CC1}
\Hom(\mathscr P,\mathcal{B}R)
\xrightarrow{\sim}
\Hom(\mathscr P_B,\mathcal{B}\mathbf G_{m,B})
\end{equation}
and
\begin{equation}\label{CC2}
\Hom(T,\mathcal{B}R)
\xrightarrow{\sim}
\Hom(T_B,\mathcal{B}\mathbf G_{m,B}).
\end{equation}
\end{lemma}

\begin{proof}
Base change followed by $\mathcal{B}e$ respects contracted
products of torsors and hence defines an additive morphism
of Picard stacks
\[
\mathcal{B}R
\longrightarrow
\operatorname{Res}_{B/k}(\mathcal{B}\mathbf G_{m,B}).
\]
This morphism induces the identity on
$\underline{\pi}_1$ under the canonical
identifications with $R$.
It also induces an isomorphism on $\underline{\pi}_0$,
since for any $k$-scheme $T$, every
$\mathbf G_{m,B}$-torsor on $T_B$ admits a section
fppf locally on $T$ by \cite[Tag~0BUT]{StacksProject}.
Thus this morphism is an equivalence of Picard stacks.

The equivalences in \eqref{CC1} and \eqref{CC2}
now follow from the adjunction of Weil restriction,
which in \eqref{CC1} restricts to additive morphisms
and additive $2$-isomorphisms.
\end{proof}

\begin{proof}[Proof of Proposition \ref{C3}]
Choose $B$ and $Q$ as in Lemma~\ref{C2}, and put
$R:=\operatorname{Res}_{B/k}\mathbf G_{m,B}$.
The equivalences in \eqref{CC1} and \eqref{CC2}
identify $\Phi_R^0$ with the functor
\[
\Hom((\mathscr{P}\mathit{ic}(X))_B,\mathcal{B}\mathbf G_{m,B})
\longrightarrow
\Hom(X_B,\mathcal{B}\mathbf G_{m,B})
\]
given by precomposition with $\varphi_B$.
Evaluating the equivalence of stacks in
\cite[Theorem~2.2.1]{CH21} on $\operatorname{Spec}B$
shows that this functor is an equivalence.
Hence $\pi_0(\Phi_R^0)$ is an isomorphism.

Applying Lemma~\ref{B4} to the exact sequence
$0\to H\to R\to Q\to0$, we obtain the following
commutative diagram with exact rows:
\[
\vcenter{\hbox{%
\resizebox{\linewidth}{!}{%
\begin{tikzcd}[
  ampersand replacement=\&,
  column sep=1.8em,
  row sep=3.2em,
  cells={font=\small,inner xsep=1pt},
  labels={font=\footnotesize}
]
\Hom\bigl(\Pic(X,0),R\bigr)
  \arrow[r]
  \arrow[d, "\pi_1(\Phi_R^0)"',"\simeq"]
\&
\Hom\bigl(\Pic(X,0),Q\bigr)
  \arrow[r]
  \arrow[d, "\pi_1(\Phi_Q^0)"',"\simeq"]
\&
\pi_0\Hom\bigl(\mathscr{P}\mathit{ic}(X),\mathcal{B}H\bigr)
  \arrow[r]
  \arrow[d, "\pi_0(\Phi_H^0)"']
\&
\pi_0\Hom\bigl(\mathscr{P}\mathit{ic}(X),\mathcal{B}R\bigr)
  \arrow[r]
  \arrow[d, "\pi_0(\Phi_R^0)"']
\&
\pi_0\Hom\bigl(\mathscr{P}\mathit{ic}(X),\mathcal{B}Q\bigr)
  \arrow[d, "\pi_0(\Phi_Q^0)"]
\\
\Hom(X,R)
  \arrow[r]
\&
\Hom(X,Q)
  \arrow[r]
\&
H^1_{\mathrm{fppf}}(X,H)
  \arrow[r]
\&
H^1_{\mathrm{fppf}}(X,R)
  \arrow[r]
\&
H^1_{\mathrm{fppf}}(X,Q).
\end{tikzcd}%
}%
}}
\]
The vertical arrows are identified as in \eqref{P0} and \eqref{P1},
and the first two are isomorphisms.
Since $\pi_0(\Phi_R^0)$ is an isomorphism, the five lemma
shows that $\pi_0(\Phi_H^0)$ is injective for any affine
$k$-group $H$ of finite type.
Applying this to $Q$ and using the five lemma again,
we conclude that $\pi_0(\Phi_H^0)$ is an isomorphism.
\end{proof}

\begin{proposition}\label{C4}
The homomorphism $\pi_0(\Phi_G^0)$ is injective.
\end{proposition}

\begin{proof}
First suppose that $\Hom(\mathbf G_m,G)=0$.
By Lemma~\ref{C1} and the identity $c_0\circ\varphi=\varphi_0$,
the assertion follows from Proposition~\ref{A2} applied with
$S=\varnothing$.

For general $G$, we construct an exact sequence
\[
0\longrightarrow L\longrightarrow G
\longrightarrow Q\longrightarrow 0
\]
with $L$ an affine $k$-group of finite type and
$\operatorname{Hom}(\mathbf G_m,Q)=0$.
Since $G^0$ is of finite type, we may choose,
by \cite[Theorem~2.3(i)]{Bri16}, an affine closed
subgroup $L\subset G^0$ such that $A:=G^0/L$
is an abelian variety.
Since $G$ is commutative, the fppf quotient
$Q:=G/L$ is represented by a $k$-group locally of finite type by
\cite[Exp.~VIA, Theorem~3.2 and \S~5.2]{SGA3-I},
and we have $Q^0\simeq G^0/L=A$.
Any homomorphism $\mathbf G_m\to Q$ factors through
$A$ and has finite image by
\cite[Proposition~2.5(ii)]{Bri16}, so
$\operatorname{Hom}(\mathbf G_m,Q)=0$ since
the image is smooth and connected.

Applying Lemma~\ref{B4} gives
the following commutative diagram with exact rows:
\[
\vcenter{\hbox{%
\resizebox{\linewidth}{!}{%
\begin{tikzcd}[
  ampersand replacement=\&,
  column sep=1.8em,
  row sep=3.2em,
  cells={font=\small,inner xsep=1pt},
  labels={font=\footnotesize}
]
\Hom\bigl(\Pic(X,0),Q\bigr)
  \arrow[r]
  \arrow[d,"\pi_1(\Phi^0_Q)"',"\simeq"]
\&
\pi_0\Hom\bigl(\mathscr{P}\mathit{ic}(X),\mathcal BL\bigr)
  \arrow[r]
  \arrow[d,"\pi_0(\Phi^0_L)"',"\simeq"]
\&
\pi_0\Hom\bigl(\mathscr{P}\mathit{ic}(X),\mathcal BG\bigr)
  \arrow[r]
  \arrow[d,"\pi_0(\Phi^0_G)"']
\&
\pi_0\Hom\bigl(\mathscr{P}\mathit{ic}(X),\mathcal BQ\bigr)
  \arrow[d, /tikz/arrows={tikzcd right hook[scale=2]-tikzcd to}, "\pi_0(\Phi^0_Q)"]
\\
\Hom(X,Q)
  \arrow[r]
\&
H^1_{\mathrm{fppf}}(X,L)
  \arrow[r]
\&
H^1_{\mathrm{fppf}}(X,G)
  \arrow[r]
\&
H^1_{\mathrm{fppf}}(X,Q).
\end{tikzcd}%
}%
}}
\]
The vertical arrows are identified as in \eqref{P0} and \eqref{P1},
and the first two are isomorphisms by \eqref{P1} and
Proposition~\ref{C3}, respectively.
Since $\Hom(\mathbf G_m,Q)=0$, the first part of the proof
shows that $\pi_0(\Phi_Q^0)$ is injective.
Thus the five lemma shows that $\pi_0(\Phi_G^0)$ is injective.
\end{proof}

\begin{lemma}\label{C5}
Let $Y$ be a smooth geometrically connected curve over $k$.
For any $\xi\in H^1_{\mathrm{fppf}}(Y,G)$, there exist
a finite Galois extension $K/k$, an affine subgroup
$\iota\colon H\hookrightarrow G_K$ of finite type, and
$\eta\in H^1_{\mathrm{fppf}}(Y_K,H)$ such that
$\xi_K=\iota_*(\eta)$.
\end{lemma}

\begin{proof}
Fix a separable closure $k^s$ of $k$, and write
$\xi^{\text{\'et}}$ for the image of $\xi$ in
$H^1_{\mathrm{fppf}}(Y,G^{\text{\'et}})$.
Since $G^{\text{\'et}}$ is the union of its \'etale
$k$-subgroups $C$ for which $C(k^s)$ is finitely generated,
\cite[Tags~0DDU and~03Q5]{StacksProject} shows that
$\xi^{\text{\'et}}$ comes from
$H^1_{\mathrm{fppf}}(Y,C)$ for some such $C$.

Choose a finite Galois extension $K/k$ such that $C_K$
is constant, and denote its torsion subgroup by $D$.
Since $C_K/D\simeq\mathbb Z^r$ for some $r\geq0$ and
$H^1_{\mathrm{fppf}}(Y_K,\mathbb Z^r)=0$ by
\cite[Exp.~VIII, Proposition~5.1]{SGA7-I},
exactness shows that $\xi_K$ comes from a class
$\xi_1\in H^1_{\mathrm{fppf}}(Y_K,G_1)$, where
$G_1:=G_K\times_{(G^{\text{\'et}})_K}D$
is of finite type.

By \cite[Theorem~2.3(i)]{Bri16}, there is an exact sequence
\[
0\longrightarrow L_1\longrightarrow G_1
\xrightarrow{q_1}A_1\longrightarrow0,
\]
where $L_1$ is affine of finite type and $A_1$
is an abelian variety.
Since $H^1_{\mathrm{fppf}}(Y_K,A_1)$ is torsion by
\cite[Tags~0H8E and~0AFA]{StacksProject}, choose $n\geq1$ such that
$([n]\circ q_1)_*(\xi_1)=0$.
Write $H:=\ker([n]\circ q_1)$, and denote its inclusion
in $G_K$ by $\iota$.
As an extension of $A_1[n]$ by $L_1$, the group $H$
is affine of finite type, and exactness gives
$\eta\in H^1_{\mathrm{fppf}}(Y_K,H)$ such that
$\xi_K=\iota_*(\eta)$.
\end{proof}

We now prove our main result on geometric class field
theory for proper curves.

\begin{theorem}\label{C8}
The functor
$\Phi_G^0$
is an equivalence of Picard groupoids.
\end{theorem}

\begin{proof}
By Lemma \ref{B2}, it remains to prove the surjectivity of $\pi_0(\Phi_G^0)$,
so let $\xi\in H^1_{\mathrm{fppf}}(X,G)$.
By Lemma~\ref{C5}, there exist a finite Galois extension
$K/k$ and an affine subgroup
$\iota\colon H\hookrightarrow G_K$ of finite type
such that $\xi_K$ lies in the image of $\iota_*$.
By Proposition~\ref{C3} applied over $K$ and
functoriality with respect to $\iota$,
there exists a class
$f_K\in\pi_0\Hom\bigl(\mathscr{P}ic(X_K),BG_K\bigr)$
satisfying $\pi_0(\Phi_{G_K}^0)(f_K)=\xi_K$.
The canonical homomorphism
$j\colon G\to\operatorname{Res}_{K/k}(G_K)$
is identified after base change to $K$ with the
diagonal embedding of $G_K$ into a finite product
of copies of $G_K$, so its quotient
$Q:=\operatorname{Res}_{K/k}(G_K)/G$
is a $k$-group locally of finite type by
\cite[Exposé~VI$_{\mathrm A}$, Theorem~3.2]{SGA3-I},
giving an exact sequence
\begin{equation}\label{C9}
0\longrightarrow G
\longrightarrow\operatorname{Res}_{K/k}(G_K)
\longrightarrow Q\longrightarrow0.
\end{equation}
Since direct image along the finite \'etale morphism
$\operatorname{Spec}K\to\operatorname{Spec}k$ is exact,
derived adjunction and Lemma~\ref{B3} give
$\pi_0\Hom\bigl(
\mathscr{P}ic(X),
\mathcal B(\operatorname{Res}_{K/k}(G_K))
\bigr)
\simeq
\pi_0\Hom\bigl(\mathscr{P}ic(X_K),BG_K\bigr)$.
This identification is compatible with pullback along
$\varphi$, and the corresponding isomorphism
$H^1_{\mathrm{fppf}}
\bigl(X,\operatorname{Res}_{K/k}(G_K)\bigr)
\simeq H^1_{\mathrm{fppf}}(X_K,G_K)$
sends $j_*\xi$ to $\xi_K$.
Thus $f_K$ determines a class
$a\in\pi_0\Hom\bigl(
\mathscr{P}ic(X),
\mathcal B(\operatorname{Res}_{K/k}(G_K))
\bigr)$ satisfying
$\pi_0\bigl(\Phi_{\operatorname{Res}_{K/k}(G_K)}^0\bigr)(a)
=j_*\xi$.

Applying Lemma~\ref{B4} to the exact sequence
\eqref{C9}, we obtain the following
commutative diagram with exact rows:
\[
\vcenter{\hbox{%
\resizebox{\linewidth}{!}{%
\begin{tikzcd}[
  ampersand replacement=\&,
  column sep=1.8em,
  row sep=3.2em,
  cells={font=\small,inner xsep=1pt},
  labels={font=\footnotesize}
]
\Hom\bigl(\Pic(X,0),Q\bigr)
  \arrow[r]
  \arrow[d, "\pi_1(\Phi_Q^0)"', "\simeq"]
\&
\pi_0\Hom\bigl(\mathscr{P}ic(X),\mathcal BG\bigr)
  \arrow[r]
  \arrow[d, "\pi_0(\Phi_G^0)"']
\&
\pi_0\Hom\bigl(
  \mathscr{P}ic(X),
  \mathcal B(\operatorname{Res}_{K/k}(G_K))
\bigr)
  \arrow[r]
  \arrow[d,
    "\pi_0(\Phi_{\operatorname{Res}_{K/k}(G_K)}^0)"']
\&
\pi_0\Hom\bigl(\mathscr{P}ic(X),\mathcal BQ\bigr)
  \arrow[d, /tikz/arrows={tikzcd right hook[scale=2]-tikzcd to}, "\pi_0(\Phi_Q^0)"]
\\
\Hom(X,Q)
  \arrow[r]
\&
H^1_{\mathrm{fppf}}(X,G)
  \arrow[r]
\&
H^1_{\mathrm{fppf}}
\bigl(X,\operatorname{Res}_{K/k}(G_K)\bigr)
  \arrow[r]
\&
H^1_{\mathrm{fppf}}(X,Q).
\end{tikzcd}%
}%
}}
\]
The vertical arrows are identified as in \eqref{P0} and \eqref{P1},
and the first is an isomorphism.
Since $\pi_0(\Phi_Q^0)$ is injective by Proposition~\ref{C4},
a diagram chase using $a$ shows that $\xi$ lies in the
image of $\pi_0(\Phi_G^0)$.
Thus $\pi_0(\Phi_G^0)$ is surjective.
\end{proof}

\begin{remark}
A Picard-stack formulation of geometric class field theory already
appears in \cite[Expos\'e~XVIII, Th\'eor\`eme~1.5.2]{SGA4-III},
which establishes a universal coefficient formula for smooth
projective relative curves with suitable Picard-stack coefficients.
It may be possible to deduce Theorem~\ref{C8} using this result.
\end{remark}

\section{Geometric class field theory for open curves}
\label{O}
Throughout this section, unless otherwise stated,
$G$ denotes a $k$-group locally of finite type.
We retain the notation
of Section~\ref{U}.
Inductive systems of Picard groupoids, compatible
families, and inductive limits are defined in Appendix~\ref{indproj}.
For any $\mathfrak m\in I_S$, we regard the rigidified
Picard scheme $\Pic(X,\mathfrak m)$ as a discrete
Picard stack.
The transition homomorphisms $r_{\mathfrak n,\mathfrak m}$
define an inductive system of Picard groupoids
$\Hom(\Pic(X,\mathfrak m),\mathcal{B}G)$ indexed by $I_S$,
and the Abel--Jacobi morphisms $\varphi_{\mathfrak m}$
define a compatible family of additive functors to
$\Hom(U,\mathcal{B}G)$, hence an additive functor
\[
\Phi_G\colon
\varinjlim_{\mathfrak m\in I_S}
\Hom\bigl(\Pic(X,\mathfrak m),\mathcal{B}G\bigr)
\longrightarrow
\Hom(U,\mathcal{B}G).
\]
By Lemma~\ref{B3} and the compatibility of $\pi_0$ and
$\pi_1$ with inductive limits, the induced
homomorphisms are identified with
\begin{align}
\pi_0(\Phi_G)\colon
\varinjlim_{\mathfrak m}
\operatorname{Ext}^1
\bigl(\Pic(X,\mathfrak m),G\bigr)
&\hookrightarrow
H^1_{\mathrm{fppf}}(U,G),
\label{P3}\\
\pi_1(\Phi_G)\colon
\varinjlim_{\mathfrak m}
\Hom\bigl(\Pic(X,\mathfrak m),G\bigr)
&\xrightarrow{\sim}
\Hom(U,G).
\label{P4}
\end{align}
Thus $\pi_0(\Phi_G)$ is injective by
Corollary~\ref{A2} and $\pi_1(\Phi_G)$ is an
isomorphism by Proposition~\ref{A1}.
For the rest of this section, unless otherwise stated,
we assume that $S\ne\varnothing$.

\begin{proposition}\label{D1}
For any affine $k$-group $H$ of finite type, the homomorphism $\pi_0(\Phi_H)$ is an isomorphism.
\end{proposition}

\begin{proof}
Choose $B$ and $Q$ as in Lemma~\ref{C2}, and put
$R:=\operatorname{Res}_{B/k}\mathbf G_{m,B}$.
To prove that $\pi_0(\Phi_R)$ is surjective,
we first show that the restriction homomorphism
$\Pic(X_B)\to\Pic(U_B)$ is surjective.
Write $B_{\mathrm{red}}=\prod_i k_i$, where each
$k_i$ is a finite extension of $k$. 
Since each $X_{k_i}$ is a regular curve,
$\operatorname{Pic}(X_{k_i})\to\operatorname{Pic}(U_{k_i})$
is surjective by \cite[Tag~0BD9]{StacksProject}, so
$\operatorname{Pic}(X_{B_{\mathrm{red}}})\to
\operatorname{Pic}(U_{B_{\mathrm{red}}})$
is surjective.
Let $\mathfrak n$ be the nilradical of $B$, and
choose $N\geq1$ such that $\mathfrak n^N=0$.
For $1\leq r<N$, let $\mathcal I_r$ be the ideal
sheaf defining the closed immersion
$X_{B/\mathfrak n^r}\hookrightarrow
X_{B/\mathfrak n^{r+1}}$, so that $\mathcal I_r^2=0$
and $\mathcal I_r$ is naturally a quasi-coherent
$\mathcal O_{X_{B/\mathfrak n^r}}$-module.
Since $X_{B/\mathfrak n^r}$ is Noetherian of
dimension $1$ and $U_{B/\mathfrak n^r}$ is affine,
we have $H^2(X_{B/\mathfrak n^r},\mathcal I_r)=0$
and $H^1(U_{B/\mathfrak n^r},
\mathcal I_r|_{U_{B/\mathfrak n^r}})=0$
by \cite[Tags~02UZ and~01XB]{StacksProject}.
The exact sequence in \cite[Tag~0C6R]{StacksProject}
therefore shows that
$\operatorname{Pic}(X_{B/\mathfrak n^{r+1}})\to
\operatorname{Pic}(X_{B/\mathfrak n^r})$
is surjective and
$\operatorname{Pic}(U_{B/\mathfrak n^{r+1}})\to
\operatorname{Pic}(U_{B/\mathfrak n^r})$
is injective.
Iterating these statements and using the
surjectivity over $B_{\mathrm{red}}$, we conclude
that $\operatorname{Pic}(X_B)\to\operatorname{Pic}(U_B)$
is surjective.

Now let $T_U$ be an $R$-torsor on $U$, and let
$M_U$ be the corresponding line bundle on $U_B$
under the equivalence in \eqref{CC2}.
Then $M_U$ extends to a
line bundle $M$ on $X_B$, and by naturality of
this equivalence, the corresponding $R$-torsor
$T_X$ on $X$ satisfies $T_X|_U\simeq T_U$.
Proposition~\ref{C3} gives an additive morphism
$F\colon\mathscr{P}ic(X)\to BR$ and an isomorphism
$F\circ\varphi\simeq T_X$.
For any $\mathfrak m\in I_S$ and any $k$-scheme $T$,
choose a representative $(\mathcal L,\tau)$ of each element
of $\operatorname{Pic}(X,\mathfrak m)(T)$.
Since $\mathfrak m\ne0$, any two representatives
$(\mathcal L,\tau)$ and $(\mathcal L',\tau')$ of the same
element admit a unique isomorphism
$\alpha\colon\mathcal L\xrightarrow{\sim}\mathcal L'$
such that $\alpha|_{\mathfrak m_T}\circ\tau=\tau'$.
These unique isomorphisms make the assignment
$[\mathcal L,\tau]\mapsto\mathcal L$ compatible with
base change and tensor products, defining an additive
morphism
$\beta_{\mathfrak m}\colon
\operatorname{Pic}(X,\mathfrak m)\to\mathscr{Pic}(X)$
satisfying
$\beta_{\mathfrak m}\circ\varphi_{\mathfrak m}
\simeq\varphi|_U$.
Consequently,
$(F\circ\beta_{\mathfrak m})\circ\varphi_{\mathfrak m}
\simeq(F\circ\varphi)|_U\simeq T_X|_U\simeq T_U$,
so $\pi_0(\Phi_R)$ is surjective.

Applying Lemma~\ref{B4} to the exact sequence
$0\to H\to R\to Q\to0$ and taking inductive limits,
we obtain the following commutative diagram with
exact rows:
\[
\vcenter{\hbox{%
\resizebox{\textwidth}{!}{%
\begin{tikzcd}[
  ampersand replacement=\&,
  column sep=1.2em,
  row sep=3.2em,
  cells={font=\small,inner xsep=1pt},
  labels={font=\footnotesize}
]
\displaystyle
\varinjlim_{\mathfrak m}
\Hom\bigl(\Pic(X,\mathfrak m),R\bigr)
  \arrow[r]
  \arrow[d,"\pi_1(\Phi_R)"', "\simeq"]
\&
\displaystyle
\varinjlim_{\mathfrak m}
\Hom\bigl(\Pic(X,\mathfrak m),Q\bigr)
  \arrow[r]
  \arrow[d,"\pi_1(\Phi_Q)"', "\simeq"]
\&
\displaystyle
\varinjlim_{\mathfrak m}\operatorname{Ext}^1(\Pic(X,\mathfrak m),H)
  \arrow[r]
  \arrow[d,"\pi_0(\Phi_H)"']
\&
\displaystyle
\varinjlim_{\mathfrak m}\operatorname{Ext}^1(\Pic(X,\mathfrak m),R)
  \arrow[r]
  \arrow[d,"\pi_0(\Phi_R)"', "\simeq"]
\&
\displaystyle
\varinjlim_{\mathfrak m}\operatorname{Ext}^1(\Pic(X,\mathfrak m),Q)
  \arrow[d, /tikz/arrows={tikzcd right hook[scale=2]-tikzcd to}, "\pi_0(\Phi_Q)"]
\\
\Hom(U,R)
  \arrow[r]
\&
\Hom(U,Q)
  \arrow[r]
\&
H^1_{\mathrm{fppf}}(U,H)
  \arrow[r]
\&
H^1_{\mathrm{fppf}}(U,R)
  \arrow[r]
\&
H^1_{\mathrm{fppf}}(U,Q).
\end{tikzcd}%
}%
}}
\]
The vertical arrows are identified as in \eqref{P3} and \eqref{P4},
with the first two being isomorphisms and the last being
injective.
Since $\pi_0(\Phi_R)$ is an isomorphism, the five lemma
shows that $\pi_0(\Phi_H)$ is an isomorphism.
\end{proof}

We now prove our main result on geometric class field
theory for open curves.

\begin{theorem}\label{D5}
The functor
$\Phi_G$
is an equivalence of Picard groupoids.
\end{theorem}

\begin{proof}
It remains to prove the surjectivity of
$\pi_0(\Phi_G)$,
so let $\xi\in H^1_{\mathrm{fppf}}(U,G)$.
By Lemma~\ref{C5}, there exist a finite Galois extension
$K/k$ and an affine subgroup
$\iota\colon H\hookrightarrow G_K$ of finite type
such that $\xi_K$ lies in the image of
$\iota_*$.
By Proposition~\ref{D1} applied over $K$, functoriality with
respect to $\iota$, and cofinality, 
there exist $\mathfrak m\in I_S$ and a class
$f_K\in\operatorname{Ext}^1
(\operatorname{Pic}(X,\mathfrak m)_K,G_K)$
whose pullback along $\varphi_{\mathfrak m,K}$ is $\xi_K$.
Let $j\colon G\to\operatorname{Res}_{K/k}(G_K)$ be the
canonical homomorphism corresponding to $\operatorname{id}_{G_K}$
under the adjunction of Weil restriction, and put
$Q:=\operatorname{Res}_{K/k}(G_K)/G$.
Since direct image along the finite étale morphism
$\operatorname{Spec}K\to\operatorname{Spec}k$ is exact,
derived adjunction gives
$
\operatorname{Ext}^1\bigl(
\Pic(X,\mathfrak m),
\operatorname{Res}_{K/k}(G_K)
\bigr)
\simeq
\operatorname{Ext}^1\bigl(
\Pic(X,\mathfrak m)_K,G_K
\bigr)
$.
This identification is compatible with pullback along
$\varphi_{\mathfrak m}$, and the corresponding isomorphism
$H^1_{\mathrm{fppf}}(U,\operatorname{Res}_{K/k}(G_K))
\simeq H^1_{\mathrm{fppf}}(U_K,G_K)$
sends $j_*\xi$ to $\xi_K$.
Thus $f_K$ determines a class
$a\in\displaystyle\varinjlim_{\mathfrak m}
\operatorname{Ext}^1\bigl(\Pic(X,\mathfrak m),
\operatorname{Res}_{K/k}(G_K)
\bigr)$
satisfying
$\pi_0\bigl(\Phi_{\operatorname{Res}_{K/k}(G_K)}\bigr)(a)
=j_*\xi$.

Applying Lemma~\ref{B4} to the exact sequence~\eqref{C9}
and taking inductive limits, we obtain the following
commutative diagram with exact rows:
\[
\vcenter{\hbox{%
\resizebox{\linewidth}{!}{%
\begin{tikzcd}[
  ampersand replacement=\&,
  column sep=1.8em,
  row sep=3.2em,
  cells={font=\small,inner xsep=1pt},
  labels={font=\footnotesize}
]
\displaystyle
\varinjlim_{\mathfrak m}
\Hom\bigl(\Pic(X,\mathfrak m),Q\bigr)
  \arrow[r]
  \arrow[d, "\pi_1(\Phi_Q)"', "\simeq"]
\&
\displaystyle
\varinjlim_{\mathfrak m}
\operatorname{Ext}^1\bigl(\Pic(X,\mathfrak m),G\bigr)
  \arrow[r]
  \arrow[d, "\pi_0(\Phi_G)"']
\&
\displaystyle
\varinjlim_{\mathfrak m}
\operatorname{Ext}^1\bigl(
  \Pic(X,\mathfrak m),
  \operatorname{Res}_{K/k}(G_K)
\bigr)
  \arrow[r]
  \arrow[d,
    "\pi_0(\Phi_{\operatorname{Res}_{K/k}(G_K)})"']
\&
\displaystyle
\varinjlim_{\mathfrak m}
\operatorname{Ext}^1\bigl(\Pic(X,\mathfrak m),Q\bigr)
  \arrow[d, /tikz/arrows={tikzcd right hook[scale=2]-tikzcd to}, "\pi_0(\Phi_Q)"]
\\
\Hom(U,Q)
  \arrow[r]
\&
H^1_{\mathrm{fppf}}(U,G)
  \arrow[r]
\&
H^1_{\mathrm{fppf}}
\bigl(U,\operatorname{Res}_{K/k}(G_K)\bigr)
  \arrow[r]
\&
H^1_{\mathrm{fppf}}(U,Q).
\end{tikzcd}%
}%
}}
\]
The vertical arrows are identified as in \eqref{P3} and \eqref{P4},
and the first is an isomorphism while the last is injective.
A diagram chase using $a$ shows that $\pi_0(\Phi_G)$
is surjective.
\end{proof}

\begin{remark}\label{D8}
Theorem~\ref{D5} does not hold in general when $S=\varnothing$.
More precisely, the additive functor
$\Phi_G\colon\Hom(\Pic(X,0),\mathcal BG)
\to\Hom(X,\mathcal BG)$
induced by $\varphi_0$ need not be an equivalence
of Picard groupoids.
Indeed, for $X=\mathbf P^1$ and $G=\mathbf G_m$,
we have $\Pic(X,0)\simeq\mathbf Z$, and hence
\[
\pi_0\Hom(\Pic(X,0),\mathcal B\mathbf G_m)
\simeq\operatorname{Ext}^1(\mathbf Z,\mathbf G_m)
\simeq H^1_{\mathrm{fppf}}(k,\mathbf G_m)=0,
\]
whereas
\[
\pi_0\Hom(X,\mathcal B\mathbf G_m)
\simeq H^1_{\mathrm{fppf}}(X,\mathbf G_m)
\simeq\mathbf Z.
\]
Thus $\pi_0(\Phi_G)$ is not surjective.
\end{remark}

\begin{corollary}
\label{D6}
Let $\mathfrak m_{\mathrm{red}}:=\sum_{s\in S}s$.
If $G$ is of
multiplicative type,
there is an equivalence of Picard groupoids
\[
\Hom(\Pic(X,\mathfrak m_{\mathrm{red}}),BG)
\xrightarrow{\sim}
\Hom(U,BG).
\]
\end{corollary}

\begin{proof}
For any $\mathfrak m\geq\mathfrak m_{\mathrm{red}}$,
we have an exact sequence
\[
0\longrightarrow W_{\mathfrak m}:=\ker\bigl(
r_{\mathfrak m,\mathfrak m_{\mathrm{red}}}
\bigr)
\longrightarrow\Pic(X,\mathfrak m)
\longrightarrow
\Pic(X,\mathfrak m_{\mathrm{red}})
\longrightarrow 0.
\]
The ideal
$
I:=
\ker\left(
\Gamma(\mathfrak m,\mathcal O_{\mathfrak m})
\longrightarrow
\Gamma(\mathfrak m_{\mathrm{red}},
\mathcal O_{\mathfrak m_{\mathrm{red}}})
\right)
$
is nilpotent, and
$
W_{\mathfrak m}(R)=1+(I\otimes_k R)
$
for any $k$-algebra $R$.
The filtration
\[
W_{\mathfrak m}=1+I
\supset 1+I^2
\supset\cdots\supset 1
\]
has successive quotients
$
(1+I^j)/(1+I^{j+1})
\simeq
\mathbf G_a^{\dim_k(I^j/I^{j+1})},
$
so $W_{\mathfrak m}$ is a split unipotent $k$-group.
Since $G$ is of multiplicative type, it is affine by
\cite[Exposé~IX, Proposition~2.1(a)]{SGA3-II}
and hence of finite type, so
\cite[Exposé~XVII, Theorem~6.1.1~A(ii)]{SGA3-II}
implies that $\operatorname{Hom}(W_{\mathfrak m},G)=0$
and $\operatorname{Ext}^1(W_{\mathfrak m},G)=0$.
The Hom--Ext long exact sequence therefore yields
isomorphisms
\[
\begin{aligned}
\Hom(
\Pic(X,\mathfrak m_{\mathrm{red}}),G)
&\xrightarrow{\sim}
\Hom(\Pic(X,\mathfrak m),G),\\
\operatorname{Ext}^1(
\Pic(X,\mathfrak m_{\mathrm{red}}),G)
&\xrightarrow{\sim}
\operatorname{Ext}^1(
\Pic(X,\mathfrak m),G),
\end{aligned}
\]
and the assertion follows from Theorem~\ref{D5} and cofinality.
\end{proof}

\begin{corollary}\label{D9}
Let $G$ be a finite $k$-group and allow $S$ to be empty.
The functor
$\Phi_G$ is an equivalence of Picard groupoids.
\end{corollary}

\begin{proof}
This follows from Theorem~\ref{D5} when $S\ne\varnothing$
and from Lemma~\ref{C1} and Theorem~\ref{C8} when
$S=\varnothing$.
\end{proof}

\begin{corollary}\label{D7}
Let $G$ be a finite $k$-group and allow $S$ to be empty.
Assume that $U(k)\neq\varnothing$ and fix $x_0\in U(k)$.
Pullback along the morphisms
$\widetilde\varphi_{\mathfrak m}\colon U\to J_{X,\mathfrak m}$
induces an isomorphism of abelian groups
\[
\varinjlim_{\mathfrak m}\operatorname{Ext}^1(J_{X,\mathfrak m},G)
\xrightarrow{\sim}
\frac{H^1_{\mathrm{fppf}}(U,G)}
{H^1_{\mathrm{fppf}}(k,G)}.
\]
\end{corollary}

\begin{proof}
For any $\mathfrak m\in I_S$, the exact sequence
\[
0\longrightarrow J_{X,\mathfrak m}
\longrightarrow\Pic(X,\mathfrak m)
\longrightarrow\mathbf Z
\longrightarrow0
\]
splits via $\varphi_{\mathfrak m}(x_0)$, compatibly
with the transition morphisms.
Applying $\operatorname{Ext}^{1}(-,G)$, using
$\operatorname{Ext}^{1}(\mathbf Z,G)
\simeq H^1_{\mathrm{fppf}}(k,G)$
(see \cite[Tag~03F1]{StacksProject}),
and taking inductive limits, we obtain the following
commutative diagram with exact rows:
\[
\begin{tikzcd}
0 \arrow[r]
&
H^1_{\mathrm{fppf}}(k,G)
\arrow[r]
\arrow[d, equal]
&
{\displaystyle\varinjlim_{\mathfrak m}
\operatorname{Ext}^1
(\Pic(X,\mathfrak m),G)}
\arrow[r]
\arrow[d, "\pi_0(\Phi_G)"', "\simeq"]
&
{\displaystyle\varinjlim_{\mathfrak m}
\operatorname{Ext}^1
(J_{X,\mathfrak m},G)}
\arrow[r]
\arrow[d]
&
0
\\
0 \arrow[r]
&
H^1_{\mathrm{fppf}}(k,G)
\arrow[r]
&
H^1_{\mathrm{fppf}}(U,G)
\arrow[r]
&
{\displaystyle
\frac{H^1_{\mathrm{fppf}}(U,G)}
{H^1_{\mathrm{fppf}}(k,G)}}
\arrow[r]
&
0.
\end{tikzcd}
\]
The commutativity follows from the fact that
$\varphi_{\mathfrak m}$ corresponds to
$(\widetilde\varphi_{\mathfrak m},1)$
under the splitting
$\operatorname{Pic}(X,\mathfrak m)
\simeq J_{X,\mathfrak m}\times\mathbf Z$.
Since $\pi_0(\Phi_G)$ is an isomorphism by Corollary~\ref{D9},
the assertion follows from the five lemma.
\end{proof}

\begin{remark}
If $k$ is algebraically closed of positive characteristic
and $G$ is a finite $k$-group, then
$H^1_{\mathrm{fppf}}(k,G)=0$.
Thus Corollary~\ref{D7} recovers the theorem of Cais and Otabe
\cite[Theorem~2.1]{CO25}.
\end{remark}

\section{Nori fundamental gerbes and Brion fundamental groups}

\subsection{Nori fundamental gerbes}
An \emph{affine gerbe} over $k$ is an fpqc gerbe
with affine diagonal; see \cite[Section~3]{BV15}.
An affine gerbe $\Gamma$ is \emph{abelian} if the
automorphism group scheme $\operatorname{Aut}_K(\xi)$
is commutative for some field extension $K/k$
and some $\xi\in\Gamma(K)$;
see \cite[Definition~A.3]{BB}.
It is \emph{neutral} if $\Gamma(k)\ne\varnothing$,
in which case a choice of $\xi\in\Gamma(k)$ gives
an equivalence
$\Gamma\simeq\mathcal B\operatorname{Aut}_k(\xi)$;
see \cite[Remark~5.15]{BV15}.
By \cite[Proposition~A.6]{BB}, every affine gerbe $\Gamma$
admits a maximal abelian quotient $\Gamma\to\Gamma^{\mathrm{ab}}$,
where $\Gamma^{\mathrm{ab}}$ is an affine abelian gerbe.
For any affine abelian gerbe $\Delta$, precomposition with
this morphism induces an equivalence
$\Hom(\Gamma^{\mathrm{ab}},\Delta)\xrightarrow{\sim}\Hom(\Gamma,\Delta)$.

A \emph{finite stack} over $k$ is an fppf stack
$\mathcal X$ admitting an fppf cover
$V\to\mathcal X$ such that $V$ and
$V\times_{\mathcal X}V$ are finite $k$-schemes.
A \emph{finite gerbe} is a finite stack that is
an fppf gerbe.
Any finite stack is an fpqc stack;
see \cite[Definition~4.1 and the following paragraph]{BV15}.
A \emph{profinite gerbe} is an fpqc gerbe equivalent
to a projective limit of finite gerbes;
see \cite[Definitions~4.1 and~4.6]{BV15}.
Any finite gerbe is a profinite gerbe, and any
profinite gerbe is an affine gerbe.

\begin{lemma}\label{E1}
Let $\mathcal G$ be an fpqc gerbe over $k$.
Suppose that there exist a field extension $K/k$
and an object $\xi\in\mathcal G(K)$ such that
$\operatorname{Aut}_K(\xi)$ is a profinite group scheme over $K$.
Then $\mathcal G$ is a profinite gerbe.
\end{lemma}

\begin{proof}
Write $G=\operatorname{Aut}_K(\xi)$.
Since $\mathcal G_K\simeq\mathcal BG$,
$\mathcal G$ is an affine gerbe by fpqc descent.
By \cite[Section~8]{BVFG}, we may write
$\mathcal G\simeq\displaystyle\varprojlim_i\mathcal G_i$,
where each $\mathcal G_i$ is an affine gerbe of finite type
over $k$ and each projection $\mathcal G\to\mathcal G_i$
is locally full.
Let $\xi_i\in\mathcal G_i(K)$ be the image of $\xi$,
and put $G_i=\operatorname{Aut}_K(\xi_i)$.
The induced homomorphism $G\to G_i$ is faithfully flat
by \cite[Definition~3.4]{BVFG}.
Since $G_i$ is a quotient of the profinite group scheme $G$
and is of finite type over $K$, it is finite over $K$.
Thus each $\mathcal G_i$ is a finite gerbe
by \cite[Proposition~B.6(3)]{TZ19},
and hence $\mathcal G$ is profinite.
\end{proof}

\begin{definition}[{\cite[Definition~5.1]{BV15}}]
A \emph{Nori fundamental gerbe} of a fibered category
$\mathcal X$ is a profinite gerbe $\Pi^\mathrm N_{\mathcal X/k}$
equipped with a morphism $\mathcal X\to\Pi^\mathrm N_{\mathcal X/k}$
such that, for any finite stack $\Gamma$ over $k$,
precomposition induces an equivalence
\[
\Hom(\Pi^\mathrm N_{\mathcal X/k},\Gamma)
\xrightarrow{\sim}
\Hom(\mathcal X,\Gamma).
\]
\end{definition}

The same universal property holds for any profinite gerbe $\Gamma$;
see \cite[Proposition~5.2]{BV15}.
It exists if $\mathcal X$ is a geometrically connected and
geometrically reduced algebraic stack of finite type over $k$;
see \cite[Corollary~5.8]{BV15}.

For $x_0\in\mathcal X(k)$, a \emph{Nori fundamental group}
of $\mathcal X$ based at $x_0$ is a profinite group scheme
$\pi^N(\mathcal X,x_0)$ equipped with bijections between
$\Hom(\pi^N(\mathcal X,x_0),G)$ and the isomorphism classes
of pointed $G$-torsors on $(\mathcal X,x_0)$,
natural in finite group schemes $G$ over $k$;
see \cite[Section~4 and Definition~5.9]{BVFG}.
For a reduced connected $k$-scheme of finite type,
this definition agrees with Nori's original definition;
see \cite[Chapter~II, Section~1]{Nor82}.

If $\mathcal X$ admits a Nori fundamental gerbe,
then $\pi^\mathrm N(\mathcal X,x_0)$ exists.
The image of $x_0$ under the structural morphism
induces an equivalence
$\Pi^\mathrm N_{\mathcal X/k}\simeq\mathcal B\pi^\mathrm N(\mathcal X,x_0)$;
see \cite[Remark~5.15]{BV15}.

\begin{lemma}\label{bc}
Let $\mathcal X$ be a fibered category admitting a Nori fundamental gerbe, and let
$K/k$ be a finite separable extension.
Then $\mathcal X_K$ admits a Nori fundamental gerbe,
and the canonical morphism
\[
\Pi^{\mathrm N,\mathrm{ab}}_{\mathcal X_K/K}
\longrightarrow
(\Pi^{\mathrm N,\mathrm{ab}}_{\mathcal X/k})_K
\]
is an equivalence.
\end{lemma}

\begin{proof}
By \cite[Proposition~6.1]{BV15}, $\mathcal X_K$
admits a Nori fundamental gerbe and
$\Pi^\mathrm N_{\mathcal X_K/K}\simeq(\Pi^\mathrm N_{\mathcal X/k})_K$,
compatibly with the structural morphisms.
Formation of the derived subgroup of an affine group scheme
commutes with field extensions by \cite[Lemma~A.2]{BB},
so the construction in the proof of
\cite[Proposition~A.6]{BB} gives
$(\Gamma_K)^{\mathrm{ab}}\simeq(\Gamma^{\mathrm{ab}})_K$
for any affine gerbe $\Gamma$.
Applying this to $\Gamma=\Pi^\mathrm N_{\mathcal X/k}$
completes the proof.
\end{proof}

\subsection{Brion fundamental groups}
\label{subsec:brion-fundamental-groups}

We recall the constructions in
\cite[Sections~2.1, 2.2, and~3.2]{Bri20}.
Let $\mathcal A$ be an artinian abelian category
in the sense of \cite[Chapter~II, Section~4]{Gab62}.
An object of $\operatorname{Pro}(\mathcal A)$ is a projective system
$X=(X_i)_{i\in I}$ in $\mathcal A$ indexed by a small filtered poset $I$.
For $X=(X_i)_{i\in I}$ and $Y=(Y_j)_{j\in J}$, we put
\[
\Hom_{\operatorname{Pro}(\mathcal A)}(X,Y)
:=
\varprojlim_{j\in J^{\mathrm{op}}}
\varinjlim_{i\in I}
\Hom_{\mathcal A}(X_i,Y_j).
\]
The category $\operatorname{Pro}(\mathcal A)$ is abelian
with enough projective objects, and the embedding by constant
projective systems identifies $\mathcal A$ with a Serre subcategory.

For a Serre subcategory $\mathcal B\subseteq\mathcal A$,
$\operatorname{Pro}(\mathcal B)$ is a Serre subcategory of
$\operatorname{Pro}(\mathcal A)$.
The quotient functor
$Q\colon\operatorname{Pro}(\mathcal A)\to
\operatorname{Pro}(\mathcal A)/\operatorname{Pro}(\mathcal B)$
has a fully faithful left adjoint $C$.
Put $\widetilde X:=C(Q(X))$ and let
$\rho_X\colon\widetilde X\to X$ be the counit morphism.
Its kernel and cokernel belong to
$\operatorname{Pro}(\mathcal B)$;
see \cite[(2.3)]{Bri20}.

Let $\mathcal C$ be the artinian abelian category of
$k$-groups of finite type and $\mathcal F$ its Serre subcategory
of finite $k$-groups.
We apply these constructions to
$(\mathcal A,\mathcal B)=(\mathcal C,\mathcal F)$
and identify $\operatorname{Pro}(\mathcal F)$ with the category
of profinite $k$-groups.
The functor
$\varpi_0\colon\operatorname{Pro}(\mathcal C)
\to\operatorname{Pro}(\mathcal F)$
assigning the maximal profinite quotient is left adjoint
to the inclusion and hence right exact;
see \cite[Lemma~2.1 and Section~3.2]{Bri20}.
Put $\varpi_1:=L_1\varpi_0$.
For $H\in\operatorname{Pro}(\mathcal C)$, we call
$\varpi_1(H)$ the \emph{Brion fundamental group} of $H$.

By \cite[Lemma~2.6, (2.7), and Section~3.2]{Bri20},
there is a functorial exact sequence
\[
0\longrightarrow\varpi_1(H)
\longrightarrow\widetilde H
\xrightarrow{\rho_H}H
\longrightarrow\varpi_0(H)
\longrightarrow0.
\]
For a smooth connected $k$-group $H$ of finite type,
we have $\varpi_0(H)=0$, so this becomes
\[
0\longrightarrow\varpi_1(H)
\longrightarrow\widetilde H
\xrightarrow{\rho_H}H
\longrightarrow0.
\]
We call this exact sequence the \emph{universal profinite
extension} of $H$ and $(\widetilde H,\rho_H)$ the
\emph{profinite universal cover} of $H$.
For $P\in\operatorname{Pro}(\mathcal F)$,
pushout of this extension induces
a natural isomorphism
$\Hom(\varpi_1(H),P)\xrightarrow{\sim}
\operatorname{Ext}^1_{\operatorname{Pro}(\mathcal C)}(H,P)$;
see \cite[Corollary~2.7]{Bri20}.

For a finite $k$-group $G$, we have
$\operatorname{Ext}^1_{\operatorname{Pro}(\mathcal C)}(H,G)
\simeq\operatorname{Ext}^1_{\mathcal C}(H,G)$
by \cite[Remark~3.20]{Bri20}.
We identify the latter with $\operatorname{Ext}^1(H,G)$,
since the middle term of any extension of $H$ by $G$
in the category of abelian fppf sheaves is represented
by a finite locally free $G$-torsor over $H$
by \cite[Tags~049C and~02V0]{StacksProject}.
Thus pushout induces a natural isomorphism
\begin{equation}\label{brihom}
\Hom(\varpi_1(H),G)
\xrightarrow{\sim}
\operatorname{Ext}^1(H,G).
\end{equation}

\section{The abelianized fundamental gerbe}
Throughout this section, $G$ denotes a finite $k$-group.
For any $\mathfrak m\in I_S$, we denote by
$\varpi_1(J_{X,\mathfrak m})$ the Brion fundamental group
of $J_{X,\mathfrak m}$ and by
$\rho_{\mathfrak m}\colon
\widetilde J_{X,\mathfrak m}\to J_{X,\mathfrak m}$
its profinite universal cover.
Write $\varpi_1(J_{X,\mathfrak m})=\displaystyle\varprojlim_i P_i$,
where the $P_i$ range over its finite quotient $k$-groups.
By \eqref{brihom}, pushout along the quotient maps
$\varpi_1(J_{X,\mathfrak m})\twoheadrightarrow P_i$
gives exact sequences
\[
0\longrightarrow P_i
\longrightarrow E_i
\longrightarrow J_{X,\mathfrak m}
\longrightarrow0
\]
in $\mathcal C$.
Exactness of filtered projective limits in
$\operatorname{Pro}(\mathcal C)$ and the short five lemma give
$\widetilde J_{X,\mathfrak m}\simeq\displaystyle\varprojlim_i E_i$.
Since each $E_i\to J_{X,\mathfrak m}$ is finite and faithfully flat,
this projective limit is represented by a $k$-group,
and $\rho_{\mathfrak m}$ is affine and faithfully flat
with kernel $\varpi_1(J_{X,\mathfrak m})$.
Thus $\rho_{\mathfrak m}$ is an fpqc
$\varpi_1(J_{X,\mathfrak m})$-torsor.

Assume that $U(k)\ne\varnothing$ and fix $x_0\in U(k)$.
Let $\pi^\mathrm N(U,x_0)$ denote the Nori fundamental group of $U$
based at $x_0$.
Its maximal abelian quotient is canonically independent of $x_0$;
see \cite[Chapter~II, Proposition~4]{Nor82}.
We denote this quotient by $\pi^\mathrm N(U)^{\mathrm{ab}}$.
The universal properties of the Nori fundamental group
and its maximal abelian quotient give a natural isomorphism
\begin{equation}\label{nori}
\Hom\bigl(\pi^\mathrm N(U)^{\mathrm{ab}},G\bigr)
\xrightarrow{\sim}
\frac{H^1_{\mathrm{fppf}}(U,G)}
     {H^1_{\mathrm{fppf}}(k,G)}.
\end{equation}

We now generalize \cite[Theorem~4.6]{CO25}
to arbitrary base fields.

\begin{theorem}\label{F1}
There is an isomorphism of profinite $k$-groups
\[
\pi^\mathrm N(U)^{\mathrm{ab}}
  \xrightarrow{\sim}
  \varprojlim_{\mathfrak m\in I_S}\varpi_1(J_{X,{\mathfrak m}}).
\]
\end{theorem}

\begin{proof}
For any $\mathfrak m\in I_S$, the pullback
$
\widetilde\varphi_{\mathfrak m}^{*}
\widetilde J_{X,\mathfrak m}\longrightarrow U
$
of $\rho_{\mathfrak m}$ is an fpqc
$\varpi_1(J_{X,\mathfrak m})$-torsor,
pointed by $(x_0,0)$.
These pointed torsors are compatible with the transition
morphisms in $\mathfrak m$.
The universal properties of the Nori fundamental group
and its maximal abelian quotient therefore give
a homomorphism
\[
f\colon \pi^{\mathrm N}(U)^{\mathrm{ab}}
\longrightarrow
\varprojlim_{\mathfrak m}
\varpi_1(J_{X,\mathfrak m}).
\]

It suffices to show that precomposition with $f$ induces
a bijection on homomorphisms to any finite $k$-group $G$.
Since $G$ is of finite presentation over $k$, we have
a natural identification
\begin{equation}\label{F2}
\Hom\!\left(
\varprojlim_{\mathfrak m}
\varpi_1(J_{X,\mathfrak m}),G
\right)
\simeq
\varinjlim_{\mathfrak m}
\Hom(\varpi_1(J_{X,\mathfrak m}),G);
\end{equation}
see \cite[Tag~04AK]{StacksProject}.
By \eqref{brihom} and Corollary~\ref{D7},
pushout of the universal
profinite extensions of $J_{X,\mathfrak m}$ followed by pullback
along $\widetilde\varphi_{\mathfrak m}$ induces an isomorphism
\[
\varinjlim_{\mathfrak m}
\Hom(\varpi_1(J_{X,\mathfrak m}),G)
\xrightarrow{\sim}
\frac{H^1_{\mathrm{fppf}}(U,G)}
     {H^1_{\mathrm{fppf}}(k,G)}.
\]
By the construction of $f$, this isomorphism identifies with precomposition
by $f$ under the identifications \eqref{F2} and \eqref{nori}.
Thus precomposition with $f$ is an isomorphism for any finite
$k$-group $G$, and hence $f$ is an isomorphism.
\end{proof}

We now remove the assumption that $U(k)\ne\varnothing$.
Projective systems of affine gerbes, compatible families,
and projective limits are defined in Appendix~\ref{indproj}.
For any $\mathfrak m\in I_S$, let $\widetilde J_{X,\mathfrak m}$
act on $J^1_{X,\mathfrak m}$ by translation via
$\rho_{\mathfrak m}$.
Since $\rho_{\mathfrak m}$ is faithfully flat, the fpqc
quotient stack
$[J^1_{X,\mathfrak m}/\widetilde J_{X,\mathfrak m}]$
is a gerbe whose automorphism group schemes are base changes
of $\varpi_1(J_{X,\mathfrak m})$.
As $\varpi_1(J_{X,\mathfrak m})$ is profinite and commutative,
this is a profinite abelian gerbe by Lemma~\ref{E1}
and the definition of an abelian gerbe.
By functoriality of the profinite universal cover,
the transition homomorphisms $r_{\mathfrak n,\mathfrak m}$
induce a projective system of profinite abelian gerbes
$[J^1_{X,\mathfrak m}/\widetilde J_{X,\mathfrak m}]$
indexed by $I_S^{\mathrm{op}}$.

We denote by $\Pi^{\mathrm N}_{U/k}$ the Nori fundamental
gerbe of $U$ over $k$ and by $\Pi^{\mathrm N,\mathrm{ab}}_{U/k}$
its maximal abelian quotient.
We now prove the following base-point-free analogue
of Theorem~\ref{F1}.

\begin{theorem}\label{F3}
There is an equivalence of profinite abelian gerbes
\[
\Pi^{\mathrm N,\mathrm{ab}}_{U/k}
\xrightarrow{\sim}
\varprojlim_{\mathfrak m\in I_S}
[J^1_{X,\mathfrak m}/\widetilde J_{X,\mathfrak m}].
\]
\end{theorem}

\begin{proof}
For any $\mathfrak m\in I_S$, let
$U\to[J^1_{X,\mathfrak m}/\widetilde J_{X,\mathfrak m}]$
be the composite of the Abel--Jacobi morphism
$\varphi_{\mathfrak m}$ and the canonical morphism
$J^1_{X,\mathfrak m}\to
[J^1_{X,\mathfrak m}/\widetilde J_{X,\mathfrak m}]$.
By the universal properties of the Nori fundamental gerbe
and its maximal abelian quotient, this composite induces
a morphism
$\Pi^{\mathrm N,\mathrm{ab}}_{U/k}
\longrightarrow
[J^1_{X,\mathfrak m}/\widetilde J_{X,\mathfrak m}]$.
These morphisms form a compatible family and hence
induce a morphism
\[
u\colon
\Pi^{\mathrm N,\mathrm{ab}}_{U/k}
\longrightarrow
\varprojlim_{\mathfrak m}
[J^1_{X,\mathfrak m}/\widetilde J_{X,\mathfrak m}].
\]

Choose a finite separable extension $K/k$ and a point
$x_0\in U(K)$.
By Lemma~\ref{bc}, $x_0$ gives an
equivalence
$
(\Pi^{\mathrm N,\mathrm{ab}}_{U/k})_K
\simeq
\mathcal B(\pi^{\mathrm N}(U_K,x_0)^{\mathrm{ab}})
$.
For any $\mathfrak m\in I_S$, the
$\varpi_1(J_{X,\mathfrak m})_K$-torsor
\[
(\widetilde J_{X,\mathfrak m})_K
\longrightarrow (J^1_{X,\mathfrak m})_K,
\qquad
h\longmapsto
\varphi_{\mathfrak m,K}(x_0)+\rho_{\mathfrak m,K}(h),
\]
is equivariant for translation by
$(\widetilde J_{X,\mathfrak m})_K$
and induces a neutralization of
$[J^1_{X,\mathfrak m}/\widetilde J_{X,\mathfrak m}]_K$.
These neutralizations are compatible in $\mathfrak m$
and identify $u_K$ with $\mathcal Bf$, where
\[
f\colon
\pi^{\mathrm N}(U_K,x_0)^{\mathrm{ab}}
\longrightarrow
\displaystyle\varprojlim_{\mathfrak m}
\varpi_1(J_{X,\mathfrak m})_K.
\]
The $\mathfrak m$-component of $f$ corresponds to the
pointed fpqc $\varpi_1(J_{X,\mathfrak m})_K$-torsor
$\varphi_{\mathfrak m,K}^{*}
(\widetilde J_{X,\mathfrak m})_K
\simeq
\widetilde\varphi_{\mathfrak m,K}^{*}
(\widetilde J_{X,\mathfrak m})_K
\longrightarrow U_K$,
pointed by $(x_0,0)$.
By \cite[Proposition~3.15]{Bri20} and cofinality,
$f$ identifies with the isomorphism of Theorem~\ref{F1} applied over $K$.
Thus $u_K$ is an equivalence, and so is $u$ by fpqc descent
\cite[Tags~04WQ and~046N]{StacksProject}.
\end{proof}

\begin{remark}
Taking $K=k$ in the proof of Theorem~\ref{F3}
recovers Theorem~\ref{F1} when $U(k)\ne\varnothing$.
\end{remark}

\appendix
\section{Inductive and projective limits}
\label{indproj}

Let $I$ be a small filtered partially ordered set.

\begin{definition}
An \emph{inductive system of Picard groupoids}
$(\mathcal P_i,t_{ji})$ indexed by $I$ consists of
Picard groupoids $\mathcal P_i$ for $i\in I$ and
additive functors $t_{ji}\colon\mathcal P_i\to\mathcal P_j$
for $i\leq j$, satisfying
$t_{ii}=\operatorname{id}_{\mathcal P_i}$ and
$t_{\ell j}\circ t_{ji}=t_{\ell i}$
for $i\leq j\leq\ell$.
\end{definition}

\begin{definition}
For a Picard groupoid $\mathcal Q$, a
\emph{compatible family} from the inductive system
$(\mathcal P_i,t_{ji})$ to $\mathcal Q$ consists of
additive functors $F_i\colon\mathcal P_i\to\mathcal Q$
and additive natural isomorphisms
$\theta_{ji}\colon F_jt_{ji}\xrightarrow{\sim}F_i$
for $i\leq j$, satisfying
$\theta_{ii}=\operatorname{id}_{F_i}$ and
$\theta_{ji}\circ(\theta_{\ell j}t_{ji})=\theta_{\ell i}$
for $i\leq j\leq\ell$.
A morphism $(F_i,\theta_{ji})\to(F'_i,\theta'_{ji})$
is a family of additive natural isomorphisms
$\eta_i\colon F_i\xrightarrow{\sim}F'_i$
such that
$\eta_i\circ\theta_{ji}
=\theta'_{ji}\circ(\eta_jt_{ji})$
for $i\leq j$.
These families and their morphisms form a groupoid
$\operatorname{Comp}_I((\mathcal P_i),\mathcal Q)$,
with composition and identities defined componentwise.
\end{definition}

\begin{definition}
An \emph{inductive limit} of the inductive system
$(\mathcal P_i,t_{ji})$ is a Picard groupoid
$\mathcal P$ equipped with additive functors
$\iota_i\colon\mathcal P_i\to\mathcal P$
and additive natural isomorphisms
$\lambda_{ji}\colon\iota_jt_{ji}\xrightarrow{\sim}\iota_i$
for $i\leq j$, satisfying
$\lambda_{ii}=\operatorname{id}_{\iota_i}$ and
$\lambda_{ji}\circ(\lambda_{\ell j}t_{ji})=\lambda_{\ell i}$
for $i\leq j\leq\ell$, such that,
for any Picard groupoid $\mathcal Q$, the functor
$\Hom(\mathcal P,\mathcal Q)\longrightarrow
\operatorname{Comp}_I((\mathcal P_i),\mathcal Q)$
given on objects by
$F\longmapsto
\bigl((F\iota_i)_i,(F\lambda_{ji})_{i\leq j}\bigr)$
and on morphisms by
$\eta\longmapsto(\eta\iota_i)_i$
is an equivalence of groupoids.
Such an inductive limit exists;
see the construction in \cite[\S2.1, p.~2277]{JP12}.
We write $\mathcal P=\displaystyle\varinjlim_{i\in I}\mathcal P_i$,
or simply $\displaystyle\varinjlim_i\mathcal P_i$
when the index is clear from the context.
\end{definition}

The following definitions of projective systems of affine
gerbes and their projective limits are equivalent to those
in \cite[Definitions~3.3 and~3.5]{BV15}, respectively;
see also \cite[Remark~3.4]{BV15}.

\begin{definition}
A \emph{projective system of affine gerbes}
$(\Gamma_i,\Gamma_{ij},\mu_{ij\ell},\varepsilon_i)$
indexed by $I^{\mathrm{op}}$ consists of affine gerbes
$\Gamma_i$ over $k$ for $i\in I$, morphisms
$\Gamma_{ij}\colon\Gamma_j\to\Gamma_i$ for $i\leq j$,
and $2$-isomorphisms
$\mu_{ij\ell}\colon\Gamma_{ij}\Gamma_{j\ell}
\xrightarrow{\sim}\Gamma_{i\ell}$ for $i\leq j\leq\ell$
and $\varepsilon_i\colon\Gamma_{ii}
\xrightarrow{\sim}\mathrm{id}_{\Gamma_i}$ for $i\in I$.
For $i\leq j\leq\ell\leq h$, we require
$\mu_{i\ell h}\circ(\mu_{ij\ell}\Gamma_{\ell h})
=\mu_{ijh}\circ(\Gamma_{ij}\mu_{j\ell h})$
as $2$-isomorphisms
$\Gamma_{ij}\Gamma_{j\ell}\Gamma_{\ell h}
\xrightarrow{\sim}\Gamma_{ih}$.
For $i\leq j$, we also require
$\mu_{iij}=\varepsilon_i\Gamma_{ij}$ and
$\mu_{ijj}=\Gamma_{ij}\varepsilon_j$.
\end{definition}

\begin{definition}
For a category $\mathcal X$ fibered in groupoids over
$k$-schemes, a \emph{compatible family} from $\mathcal X$
to the projective system
$(\Gamma_i,\Gamma_{ij},\mu_{ij\ell},\varepsilon_i)$
consists of morphisms $F_i\colon\mathcal X\to\Gamma_i$
and $2$-isomorphisms
$\theta_{ij}\colon\Gamma_{ij}F_j\xrightarrow{\sim}F_i$
for $i\leq j$, satisfying
$\theta_{ii}=\varepsilon_iF_i$ and
$\theta_{ij}\circ(\Gamma_{ij}\theta_{j\ell})
=\theta_{i\ell}\circ(\mu_{ij\ell}F_\ell)$
for $i\leq j\leq\ell$.
A morphism $(F_i,\theta_{ij})\to(F'_i,\theta'_{ij})$
is a family of $2$-isomorphisms
$\eta_i\colon F_i\xrightarrow{\sim}F'_i$ such that
$\eta_i\circ\theta_{ij}
=\theta'_{ij}\circ(\Gamma_{ij}\eta_j)$ for $i\leq j$.
These families and their morphisms form a groupoid
$\operatorname{Comp}_{I^{\mathrm{op}}}
(\mathcal X,(\Gamma_i))$, with composition and identities
defined componentwise.
\end{definition}

\begin{definition}
A \emph{projective limit} of the projective system
$(\Gamma_i,\Gamma_{ij},\mu_{ij\ell},\varepsilon_i)$
is a category $\Gamma$ fibered in groupoids over
$k$-schemes equipped with morphisms
$p_i\colon\Gamma\to\Gamma_i$ and $2$-isomorphisms
$\lambda_{ij}\colon\Gamma_{ij}p_j\xrightarrow{\sim}p_i$
for $i\leq j$, satisfying
$\lambda_{ii}=\varepsilon_ip_i$ and
$\lambda_{ij}\circ(\Gamma_{ij}\lambda_{j\ell})
=\lambda_{i\ell}\circ(\mu_{ij\ell}p_\ell)$
for $i\leq j\leq\ell$, such that, for any category
$\mathcal X$ fibered in groupoids over $k$-schemes,
the functor
$\Hom(\mathcal X,\Gamma)\longrightarrow
\operatorname{Comp}_{I^{\mathrm{op}}}
(\mathcal X,(\Gamma_i))$
given on objects by
$F\longmapsto\bigl((p_iF)_i,(\lambda_{ij}F)_{i\leq j}\bigr)$
and on morphisms by $\eta\longmapsto(p_i\eta)_i$
is an equivalence of groupoids.
Such a projective limit exists as an fpqc stack.
We write $\Gamma=\displaystyle\varprojlim_{i\in I}\Gamma_i$,
or simply $\displaystyle\varprojlim_i\Gamma_i$ when the index is clear
from the context.
If it is nonempty, it is an fpqc gerbe by
\cite[Proposition~3.7]{BV15}.
\end{definition}

\end{document}